\documentclass[11pt]{amsart}
\usepackage{amsmath,amssymb,amsthm,mathtools}
\usepackage{comment}
\usepackage[hmargin=1.20in,vmargin=1.18in]{geometry}
\usepackage[T1]{fontenc}
\usepackage{lmodern,microtype}
\usepackage{tikz}
\usetikzlibrary{arrows.meta}
\usepackage[bookmarksopen,hidelinks]{hyperref}
\hypersetup{bookmarksdepth=2}
\makeatletter
\def\l@section{\@tocline{1}{3pt}{0pt}{}{\bfseries}}
\def\l@subsection{\@tocline{2}{0pt}{1.5em}{3em}{}}
\makeatother
\newcommand{\chH}{\check H}

\hypersetup{pdftitle={The p-curvature of the quantum connection}}
\newtheorem{theorem}{Theorem}[section]
\newtheorem{proposition}[theorem]{Proposition}

\newtheorem{lemma}[theorem]{Lemma}

\theoremstyle{definition}
\newtheorem{example}[theorem]{Example}
\newtheorem{definition}[theorem]{Definition}

\theoremstyle{remark}
\newtheorem{remark}[theorem]{Remark}

\newcommand{\C}{\mathbb{C}}
\newcommand{\R}{\mathbb{R}}
\newcommand{\Z}{\mathbb{Z}}
\newcommand{\F}{\mathbb{F}}
\newcommand{\PP}{\mathbb{P}}
\newcommand{\cM}{\mathcal{M}}
\newcommand{\cW}{\mathcal{W}}
\newcommand{\cL}{\mathcal{L}}
\newcommand{\tM}{\widetilde{\cM}}
\newcommand{\bM}{\overline{\cM}}
\newcommand{\btM}{\overline{\tM}}
\newcommand{\hM}{\widehat{\cM}}
\newcommand{\htM}{\widehat{\tM}}
\newcommand{\bW}{\overline{\cW}}
\newcommand{\hW}{\widehat{\cW}}
\newcommand{\cS}{\mathcal{S}}
\newcommand{\cZ}{\mathcal{Z}}
\newcommand{\cU}{\mathcal{U}}
\newcommand{\ev}{\mathrm{ev}}

\newcommand{\dbar}{\bar\partial}
\newcommand{\Grad}{\nabla}
\newcommand{\tensor}{\otimes}

\newcommand{\id}{\mathrm{id}}
\newcommand{\pr}{\mathrm{pr}}

\newcommand{\xu}{\mathbf u}
\numberwithin{equation}{section}
\allowdisplaybreaks[2]
\title{The $p$-curvature of the quantum connection}
\date{\today}
\author{Semon Rezchikov}
\begin{document}
\begin{abstract}
We prove Lee's conjecture on the $p$-curvature of the small quantum connection
in the setting of semipositive symplectic manifold. The innovation is to give a new 
definition of the quantum differential equation in terms of an $S^1$-equivariant line 
bundle on the moduli space of holomorphic spheres, implementing an idea of Givental. 
\end{abstract}
\maketitle
{\small\tableofcontents}

\section{Introduction}\label{sec:intro}
Quantum cohomology deforms the classical cohomological invariants 
of a symplectic manifold $(M^{2n}, \omega)$. The most classical instance of this
is the quantum product: writing $\Gamma$ for the 
image of $\pi_2(M)$ in $H_2(M, \Z)$, and writing 
\[ \Lambda = \left\{\sum_{\gamma\in\Gamma} a_\gamma Q^\gamma, a_\gamma\in\F_p, \omega(\gamma) \geq 0, \gamma=0 \text{ if } \omega(\gamma)=0, 
\#\{a_\gamma \neq 0, \omega(\gamma)<C\}<\infty \text{ for all } C\right\} 
\]
for the universal Novikov ring with $\F_p$ coefficients, Gromov-Witten invariants
of semipositive symplectic manifolds
define a graded supercommutative product $*$ on 
\[ QH^*(M, \Lambda) = H^*(M, \Lambda) \]
where we set the cohomological degree of $Q^\gamma$ to be $2c_1(\gamma)$,
which recovers the classical cup product upon applying the augmentation
\[ \epsilon: \Lambda \to \F_p, Q^0 \mapsto 1, Q^\gamma \mapsto 1 \text{ for } \gamma \neq 0. \]
Here a semipositive symplectic manifold is one for which there is no
no $\beta\in\Gamma$ with
\[
                  \omega(\beta)>0,\qquad 3-n\le c_1(\beta)<0,
\]
or equivalently either one whose symplectic form
is nonnegatively proportional to $c_1$ on $\Gamma$ or one whose minimal chern number $N$ is 
at least $n-2$; in particular, every every symplectic manifold of real dimension at most six is semipositive.

Write $C_p \subset S^1$ for the cyclic group of order $p$. 
Recall that 
\[ H^*(BC_p, \F_p) = \F_p[u]\langle \theta \rangle, |u|=2, |\theta|=1\]
where the notation means that $\theta$ is an odd variable of degree $1$, so $\theta^2=0$,
Now, just as Gromov-Witten invariants deform the cup product on $M$, certain domain-equivariant
Gromov-Witten invariants can be used to deform the total Steenrod power on the $\F_p$-cohomology
of $M$ in an analogous manner. Recall that the total Steenrod power of a class in $H^*(M, \F_p)$
is defined as follows. The diagonal $M \to M^p$ is a $C_p$-equivariant map, where we give
the domain the constant $C_p$ action and the codomain the action which permutes the factors
The map 
\[ b \mapsto St(b), H^*(M, \F_p) \to H^*_{C_p}(M, \F_p) = H^*(M, \F_p)[u]\langle \theta \rangle \]
is the pullback of $b^{\otimes p} \in H^*_{C_p}(M^p, \F_p)$ under the diagonal map
on $C_p$-Borel cohomology, where $b^{\otimes p}$ is a well-defined class because it is fixed
by the $C_p$-action on $H^*(M^p, \F_p) = H^*(M, \F_p)^{\otimes p}$. Domain equivariant define an operation 
\[ Q\Sigma_b: H^*(M, \F_p) \to H^*(M, \Lambda)[[u]]\langle \theta \rangle\]
which specializes to 
\[ x \mapsto St(b)x \]
upon applying the augmentation $\epsilon$.

We will call a class $b \in H^2(M, \Z)$ an (integral) divisor, and write $b$ also for its image in 
$H^2(M, \F_p)$. Given a divisor, one introduces the $u$-linear operator called the \emph{quantum differential operator}
\[
                         D_b=u\partial_b+b* : QH(M, \Lambda)[[u]] \to QH(M, \Lambda)[[u]]
\]
where $\partial_bQ^\gamma = b(\gamma)Q(\gamma)$ is a $u$-linear $\F_p$-derivation on the above $\Lambda$-module.

The main result of this paper is a proof of a conjecture of Lee for all semipositive symplectic manifolds
\begin{theorem}\label{t:main}
If $M$ is semipositive, then for every integral divisor and every prime
\[
                    \boxed{Q\Sigma_b=D_b^p-u^{p-1}D_b.}
\]
\end{theorem}

The right hand hand side can be interpreted as the $p$-curvature of the differential operator $D_b$ as follows. 
Suppose that $\Gamma$ is a free $\Z$-module of rank $r$; then the Novikov ring is a certain
completion of functions on $\mathbb{A}^r_{\F_p}$. The divisor $b$ defines a linear function $x_b$ on
function on $\mathbb{A}^r_{\F_p}$, and
$\partial_b$ is then simply the action of $x_b \partial_{x_b}$. The module $QH(M, \Lambda)[[u]]$ is then a trivial
bundle over $\operatorname{Spec}(\Lambda[[u]])$, and $D_b$ can be viewed as $\nabla_{u\partial_b}$
where $\nabla$ is a connection on this bundle known as the quantum connection; it is a well known fact that
this connection is \emph{flat} by the divisor axiom of Gromov-Witten theory. Given a derivation, i.e. vector field,
$X$ in characteristic $p$, the $p$-th power $\partial^p$ of partial also acts a a derivation; 
in the case of $u\partial_b$, we have that $(u\partial_b)^p = u^p \partial_b$. It is a basic fact about connections
in characteristic $p$ that that given a connection and a vector field $X$, the operator 
\[ \nabla_{X}^p - \nabla_{X^p} \]
in linear over the base ring and is not itself a differential operator. The hand side of the equation in Theorem \ref{t:main}
is thus the $p$-curvature of the quantum connection with $X = u\partial_b$.

\subsection{The quantum differential equation via the trace line}
While the quantum differential operator $D_b$ is usually introduced via the explicit formula above, 
this paper introduces another model, inspired loosely by Givental's treatment \cite{givental}.
Recall that $H^*(BS^1, \F_p) = \F_p[[u]]$ and notice that $D_b$ looks like an equivariant deformation
of the operation of quantum multiplication by $b$. Consider $\PP^1$ with the $S^1$-action
given by the inverse of the action of $S^1 \subset \C^\times$, so for $\C^* \subset \PP^1$ the action is 
$g\cdot x = g^{-1}x$. The usual definition of quantum multiplication by $b$ is not $S^1$-invariant. 
We recall the definition of $b*x$ where $x$ is the reduction mod $p$ of a class $x \in H^*(M, \Z)$.
Representing $b$ by a pseudocycle $X_b$ and $x$ by a pseudocycle $X_x$,
one considers the moduli spaces $\cM_\beta$ of $J$-holomorphic maps $u: \PP^1 \to M$ with a generic domain-dependent $J$ such that
$u_*([\PP^1]) = \beta$, and 
defines $b * x$ as the sum over $\beta$, weighted by $Q^\beta$, of the Poincar\'e duals of the homology classes
represented by the pseudocycles
\[ \ev_\infty: \{u \in \cM_\beta: u(0) \in X_x, u(1) \in X_b\} \to M. \]
Choosing $1 \in \PP^1$ for the incidence constraint $X_b$ breaks the $S^1$-symmetry of the problem.
In this paper we replace this constraint by introducing a certain line bundle over $\cM_\beta$ 
called the \emph{trace line}. Let $L_b$ be the complex line bundle on $M$ classified by $b$. Fix a unitary connection
$\Grad^{L_b}$ with curvature $-2\pi i \rho$, where the de Rham cohomology class of the closed $2$-form $\rho$
agrees with the image of $b$ in $H^2(M, \R)$. Let $\eta$ be the Fubini--Study form on $\PP^1$ with area $1$, and give
$\mathcal{O}(1)$ its standard Hermitian metric, which has a Chern connection of curvature $-2\pi i \eta$. 

Given any smooth map $u: \PP^1 \to M$, 
the degree of $u^*L_b$ is $m = \int_{\PP^1} u^*\rho$, so $u^*L_b \tensor \mathcal{O}(-m)$ has degree zero,
and the tensor product connection on the latter has curvature $-2\pi i(u^*\rho - m \eta)$, which is necessarily
an exact form. It is straightforward to assign to every closed real two-form $\eta$ on $\PP^1$ such that $\int \eta=0$ a primitive 
$\alpha_\eta$. In Lemma~\ref{lem:green} we explain how to make the map $\eta \mapsto \alpha_\eta$ $S^1$-equivariant.
Adding $2 \pi i \alpha_{u^*\rho - m \eta}$ to the tensor product connection, we get a corrected flat connection on $u^*L_b \tensor \mathcal{O}(-m)$.
We let $\mathcal{L}$ be the bundle over $\cM_\beta$ whose fiber over $u$ is the space of global
sections of $u^*L_b \tensor \mathcal{O}(-m)$ parallel with respect to this connection.

We now explain how this bundle is related to the quantum product. Let $X_b$ be the zero set of a generic section $s$ of $L_b$.
Distinguishing $1 \in \PP^1$, we have an identification
\[ \mathcal{L} \simeq \ev_1^*L_b \tensor \mathcal{O}(-m)_1\]
since a global flat section is determined by its value in any one fiber. Choosing a trivialization of the vector space $\mathcal{O}(-m)_1$
lets us define an associated section $s_{\mathcal{L}}$ of $\mathcal{L}$ via $\ev_1^*s$, and in fact
the zero set of this section is independent of the choice of trivialization of $\mathcal{O}(-m)_1$.
Thus, if there were no bubbling and $\cM_\beta = \bM_\beta$ were compact, we could write
\[ b*x = \sum_\beta Q^\beta (\ev_\infty)_{!}\bigl(c_1(\mathcal{L}) \cup \ev_0^*x\bigr). \]
The benefit of this rephrasing is that $c_1(\mathcal{L})$ does not depend on distinguishing $1$ in $\PP^1$.
Suppose that $\cM_\beta$ were a closed manifold for an $S^1$-invariant domain-dependent $J$. Then we could give $\mathcal{L}$
an $S^1$-equivariant structure by giving $\mathcal{O}(1)$ an $S^1$-equivariant structure, which we do by requiring that 
\begin{equation}
    \label{eq:equivariant-o1}
    \mathcal{O}(1)_0 \cong \chi,\qquad \mathcal{O}(1)_\infty \cong \C,
\end{equation}
where $\C$ denotes the trivial representation and $\chi$ is the inverse of the defining character of $S^1 \subset \C^\times$.
This induces equivariant structures on $\mathcal{O}(-m)$ for every $m$. 

Setting
\[\cL_a=\cL\otimes\chi^{a+m}\]
and using \eqref{eq:equivariant-o1}, we obtain
\[
\begin{aligned}
\cL_a(v)
&\cong (L_b)_{v(0)}\otimes\chi^{-m}\otimes\chi^{a+m}
 \cong (L_b)_{v(0)}\otimes\chi^a,\\
\cL_a(v)
&\cong (L_b)_{v(\infty)}\otimes\chi^{a+m}.
\end{aligned}
\]
In this paper, we make sense of $D_b$ by defining

\begin{equation}
    \label{eq:heuristic-QDE}
    D_b(xQ^\gamma) = \sum_\beta Q^{\gamma + \beta} (\ev_\infty)_{!}\bigl(c^{S^1}_1(\mathcal{L}_{b(\gamma)}) \cup \ev_0^*x\bigr).
\end{equation}

The point of the twist is that the weights at $0$ and $\infty$ are
$b(\gamma)$ and $b(\gamma)+m=b(\gamma+\beta)$, respectively. Thus
each end carries the weight of the Novikov monomial at that end.
To see where the derivative comes from, consider the constant maps.
Then $\cM_0=M$, both evaluations are the identity, and the trace line
is $L_b\otimes\chi^{b(\gamma)}$. Taking $u=c_1^{S^1}(\chi)$, we see
that the constant maps contribute
\[
    Q^\gamma(b+b(\gamma)u)\smile x
    = Q^\gamma(b\smile x)+u\partial_b(xQ^\gamma).
\]

Why should the nonconstant spheres contribute no further powers of $u$?
Here is a heuristic argument. Take $J$ independent of the domain and suppose that
$\bM_{0,2}(\beta,J)$ has no bubbling and is regular. The map
$\pi:\cM_\beta \to \cM_{0,2}(\beta,J)$ is a $\C^\times$-bundle, and one can compactify it
fiberwise to a $\PP^1$-bundle
$\bar\pi: \bM_\beta \to \bM_{0,2}(\beta,J)$
(the marked point $1$ bubbles off a constant bubble as it approaches $0$ or $\infty$ under the $\C^\times$-action).

Both $\ev_0$ and $\ev_\infty$ factor through $\bar\pi$, so the projection
formula lets us first integrate $c_1^{S^1}(\cL_a)$ over the fiber $\PP^1$.
Since the fiber has real dimension two, the result has degree
zero and hence cannot involve any positive power of $u$. Thus the earlier computation
already captures the full contribution of $\cM_\beta, \beta \neq 0$. 

Of course, we cannot choose a domain-independent $J$ with the above properties. In particular,
bubbling certainly occurs. Think of $\cM_\beta$ as the space of holomorphic sections of
$M\times\PP^1$ over $\PP^1$ in homology class $(\beta,[\PP^1])$.
Write $\bM_\beta$ for its Gromov compactification by stable maps
\cite[Chs.~5 and~8]{MS} and $\hM_\beta$ for its Uhlenbeck compactification.
The first basic theorem of this paper is that the trace line over $\cM_\beta$
extends \emph{canonically} to $\hM_\beta$ (Proposition~\ref{thm:line}).
Pulling back along $\bM_\beta\to\hM_\beta$ gives the extension to $\bM_\beta$. Now,
recalling that for any $X$ with $S^1$-action, 
\[ H^*_{C_p}(X, \F_p) = H^*_{S^1}(X, \F_p)\langle \theta \rangle \]
we restrict the action on the domain to $C_p$ and define the quantum differential operator 
by the analog of formula \eqref{eq:heuristic-QDE} using moduli spaces of $\tilde J_w$-holomorphic graphs
with $[w]$ varying over $BC_p^N$, by analogy with \cite[\S5]{seidel-connection-on-hamiltonian-floer-homology}.

Proposition~\ref{p:one} shows that $D_b$ indeed admits such a definition
in terms of the equivariant trace line.

\subsection{The quantum Steenrod operation via the trace line}
The quantum Steenrod operation is defined similarly to the quantum cup product.
One takes the analog of $\cM_\beta$ parameterized over cycles in $BC_p$,
imposes incidence with $X_b$ at $1, \zeta, \ldots, \zeta^{p-1} \in \PP^1$, with $\zeta = e^{2\pi i/p}$,
and with $X_x$ at $0 \in \PP^1$, and then evaluates at $\infty$. The next result in the paper
is that the quantum Steenrod operation also admits a description in terms of the trace line.
We replace the trace line by its tensor product with the complex regular representation
$\C[C_p]$ of $C_p$ and define the analogous operation
\[ xQ^\gamma \mapsto \sum_\beta Q^{\gamma + \beta} (\ev_\infty)_{!}\bigl(e^{C_p}(\cL_{b(\gamma)} \tensor \C[C_p]) \cup \ev_0^*x\bigr),\]
where $e^{C_p}$ is the $C_p$-equivariant Euler class. Proposition~\ref{p:steenrod} formalizes this identity.
One can immediately see, by analogy to the earlier discussion, why the nonequivariant term agrees with $x \mapsto b^{*p} *x$. 
Recall that a section $s$ of $L_b$ defined a corresponding section $s_{\cL}$
once we identified $\cL$ with $\ev_1^*L_b$. The point $1$ was arbitrary in the earlier
discussion. Write $s_{\cL,z}$ for the section obtained by replacing $1$ with $z$.
Then $s$ defines the section $(s_{\cL,1}, \ldots, s_{\cL,\zeta^{p-1}})$ of $\cL \tensor \C[C_p]$,
and the nonequivariant contribution of the Euler class computed via this section agrees precisely with $b^{*p}$.

\subsection{Pulling apart the trace lines}
We have produced an action of certain equivariant vector bundles on quantum cohomology. One naturally expects a compatibility
condition between these actions. Note that $\C[C_p] \cong \bigoplus_{j=0}^{p-1} \chi^j$ as $C_p$-representations.
In Section~\ref{sec:comp}, we degenerate the domain $\PP^1$ to a pair of spheres joined at a node in a $C_p$-equivariant manner,
so that a sum of twists of the trace line on the original $\PP^1$ specializes to one twist lying on the first $\PP^1$
and the remaining twists lying on the second $\PP^1$.
We then show that the operation induced by the original sum of twists is the composition of the operations induced by these two pieces
(Theorem~\ref{t:compose}). Thus, by induction we have a factorization
\[ Q\Sigma_b = D_{b, 0} D_b^1 \cdots D_{b,p-1}, \]
where $D_{b,0} = D_b$ and $D_{b,j}$ is the operation induced by the trace line twisted by $\chi^j$.
The computation identifying the action of the trace line with $D_b$ also shows that
\[ D_b^j = D_b + ju. \]
The result then follows from the elementary identity
\[ D_b(D_b + u) \cdots (D_b + (p-1)u) = D_b^p-u^{p-1}D_b. \]

\subsection{Previous results on quantum \texorpdfstring{$p$}{p}-curvature}
Lee formulated the divisor $p$-curvature conjecture and proved a
case for the Springer resolution in equivariant quantum cohomology for almost all
primes \cite[Corollary 5.2]{Lee}. For closed targets, Bai, Lee and Pomerleano treat
Calabi--Yau threefolds \cite[Theorem 1.5]{BLP}, and Pomerleano and
Seidel treat the anticanonical direction in the monotone case
\cite[Proposition 1.7]{PS}, in a nonlogarithmic coordinate.
Indeed, for $q$ the variable of anticanonical degree, set
$T=u\,d/dq+q^{-1}(c_1(TM)*)$. Then $[T,q]=u$ and
$(qT)^p-u^{p-1}qT=q^p T^p$. This last identity follows by
moving the $q$'s to the left in $\prod_{j=0}^{p-1}(qT-ju)$.
For other approaches see the categorical
calculation of Rezchikov \cite[Theorem~1.27]{Re} and the abstract field-theoretic
identity of Seidel \cite{ST}.

In quasimap quantum $K$-theory, Bai and Lee prove an analogue of the
divisor $p$-curvature conjecture \cite[Theorem~5.5]{BL}. At a primitive
$p$th root of unity, the $p$-curvature of the K\"ahler $q$-difference
connection along a line bundle $L$ on the ambient stack is the
descendant quantum Adams operator associated to $L$. Their proof is
closely analogous to ours. In taking the determinant of the derived
pushforward, they record the degree of $L$ on each contracted tree
at its point of attachment \cite[(5.20)]{BL}, just as in our
construction of the trace line.

\subsection{Declaration of AI use}
This paper arise out of a much larger \emph{collaboration} with OpenAI's Astra models. The author
was working on a larger project involving giving a geometric definition of the Frobenius, or the cyclotomic
structure on quantum cohomology of any symplectic manifold. The trace line first arose in that setting, with the author's attempt to define a genuine $S^1$-equivariant
flow category which captures the quantum differential equation (which is necessary to show compatibility of 
the quantum connection with the Frobenius map). As part of this investigation, it was natural
to attempt to prove the analog of the noncommutative Cartier formula of~\cite{Re} in the symplectic setting,
since the other pieces of the structure in that paper were the subject of the work, and thus the proof of the `quantum Cartier formula' would
prove the $p$-curvature conjecture by analogy to the noncommutative geometry method. The author observed to the model that in that technical setting, the formula could 
indeed be proven by
'pulling apart the obstruction bundles defining the quantum steenrod operation \emph{after restriction to near the $C_p$-fixed points}'. The model pointed out
that in fact there was an analogous proof that didn't use most of the technology, in particular the $C_p$-fixed point theory. This paper
is a revised and simplified version of the resulting AI-generated argument, which itself is based on a long collaboration between Astra and the author in which Astra
was used to compute phenomena that do not appear in this paper. 

\subsection{Acknowledgements}
The author thanks Jae Hee Lee for very pleasant discussions related to these topics.

%

\section{Pseudocycles and the Uhlenbeck Compactification}
In this paper, we rephrase certain constructions usually done with pseuodycles
via push-pull computations on compactified moduli spaces of pseudoholomorphic maps. 
While this rephrasing could be avoided for the next few sections, it is essential
for the argument of Section \ref{sec:comp}, which proves the main theorem of this paper, and 
in any case it gives a convenient language. In the setting of semipositive
symplectic manifolds, the basic fact is that instead of using the \emph{stable map}
compactification of moduli spaces of curves, one is free to use the \emph{Uhlenbeck}
compactification, which records bubbles by recording their bubbling points
the homology clases of the bubbles. This gives an alternative to the language
of pseudocycles normally utilized in this setting.

\subsection{Standing assumptions on $J$.}
As standard for holomorphic curves in semipositive symplectic manifolds,
we choose a single $\omega$-compatible almost complex structure $J$
satisfying the following conditions.
\begin{enumerate}
\renewcommand{\theenumi}{J\arabic{enumi}}
\item\label{j:simple} The linearised Cauchy--Riemann operator at every
simple $J$-holomorphic sphere is surjective.
\item\label{j:nodes} Consider any stable tree of $J$-holomorphic spheres whose
nonconstant components are simple with pairwise distinct images.
Then on the product of the moduli spaces of maps of the components of the tree
the joint evaluation at the two sidees branches of every node is
transverse to the corresponding product of the diagonals. 
\end{enumerate}

By~(\ref{j:simple}), the moduli space of unparametrised simple
spheres of class $\alpha$ has dimension
$2n+2c_1(\alpha)-6$ \cite[Theorem 2.2 and the discussion following it]{HS}.
Thus $c_1(\alpha)\ge 3-n$ whenever such a sphere exists, and
semipositivity gives $c_1(\alpha)\ge0$. By (\ref{j:nodes}),
the moduli space of simple stable trees of a fixed combinatorial type with $r$ marked points, 
$l$ edges and
nonconstant components of classes $\alpha_i$ has dimension
\begin{equation}\label{eq:treedim}
              2n+2\sum_i c_1(\alpha_i)+2r-6-2l.
\end{equation}

\subsection{Borel moduli spaces}
When computing in Borel $G$-equivariant Floer homology, one achieves 
transversality by choosing perturbation data for the pseudoholomorphic
curve equation which varies freely over a series of manifolds $BG^N$ approximating
the classifying space $BG$.

Set
\[ EC_p^N = S^{2N+1}, BC_p^N = EC_p^N/C_p. \]
Our perturbation data will be a family, depending on $EC_p^N$, 
of $(0,1)$-forms on $\PP^1$ valued in vector fields on $M$, i.e. a
smoothly varying family of complex antilinear maps
\[
      K_w(z,x):T_z\PP^1\longrightarrow T_xM, (w, z, x) \in EC_p^N \times \PP^1 \times M. 
\]
These are required to satisfy the equivariance condition
\[K_{gw}(gz,x)\circ dg=K_w(z,x).\]

For a spherical class $\beta$ put
\begin{equation}\label{eq:principal}
 \tM_{\beta, N}=\{(w,v):w\in EC_p^N,\ v:\PP^1\to M,\quad
  \dbar_J v=K_w(\cdot,v(\cdot)),\quad v_*[\PP^1]=\beta\}.
\end{equation}
The action $g(w,v)=(gw,v\circ g^{-1})$ is
free because it is free on the first coordinate; Set
\[\cM_{\beta, N}=\tM_{\beta, N}/C_p.\]

\noindent\emph{Genericity assumptions on $K$.}
With $J$ fixed, we choose an equivariant perturbation $K$ satisfying
the following generic conditions for every spherical class $\beta$.
\begin{enumerate}
\renewcommand{\theenumi}{K\arabic{enumi}}
\item\label{k:regular} At each solution of \eqref{eq:principal} the
linearisation of $(w,v)\mapsto\dbar_Jv-K_w(\cdot,v(\cdot))$ is
surjective when $w$ and $v$ vary together.
\item\label{k:matching} Let $r_1,\ldots,r_k$ vary over distinct points
of $\PP^1$. For each $i$ let $\mathcal T_i$ be a moduli space of trees of
fixed type as in~(\ref{j:nodes}), with a marked point for attachment,
and let $a_i:\mathcal T_i\to M$ be evaluation at that point. We require
\[
  (w,v,r_1,\ldots,r_k)\longmapsto \bigl(v(r_1),\ldots,v(r_k)\bigr),
  \qquad (w,v)\in\tM_{\beta, N},
\]
to be transverse to $a_1\times\cdots\times a_k$ in $M^k$.
When some attachment points are prescribed in advance, we require
the same transversality with those points held fixed.
\end{enumerate}
Both conditions also apply on the smaller approximations
$EC_p^{N'}\subset EC_p^N$ and on each open face of the cells
in $EC_p^N$ described in Appendix~\ref{app:cells}.
We can achieve this even when requiring $K$ to vanish near finitely
many prescribed domain points.

Under these conditions, the space $\cM_{\beta, N}$ is an oriented manifold of
real dimension
\begin{equation}\label{eq:D}
       D(\beta)=s+2n+2c_1(\beta),\qquad s=\dim BC_p^N=2N+1 .
\end{equation}
We orient $BC_p^N$ by the quotient of the boundary orientation of
$EC_p^N$, and orient the moduli space via the orientation of $BC_p^N$ followed by the orientation
of the determinant line of the linearized Cauchy-Riemann operator of a solution.

\subsection{Stable graphs}
The standard method for compactifying $\widetilde{\cM}_{\beta, N}$ is to view $v$
as its graph $z\mapsto(z,v(z))$, which is a $\tilde{J}_w$-holomorphic
curve in $\PP^1 \times M$ with respect to the almost complex structure
\[
 \tilde J_w(\xi,\eta)=(i\xi,J\eta-2JK_w\xi).
\]
This is tamed by $C\nu+\omega$ for large $C$ (depending only on $N$). We set
 $\btM_{\beta, N}$ to be the Gromov compactification of the parameterized moduli space $\widetilde{\cM}_{\beta, N}$
 thought of as a space of stable maps with marked points at $0$ and $\infty$ in $\PP^1$.
 We set $\bM_{\beta, N}=\btM_{\beta, N}/C_p$. There are maps $\btM_{\beta, N} \to EC_p$, 
 $\bM_{\beta, N} \to BC_p$, and elements of $\btM_{\beta, N}$ over $w$ are \emph{stable graphs}.

\begin{definition}\label{def:stable-graph}
A \emph{stable graph} over $w\in EC_p^N$ in class $\beta$ is a
$\tilde J_w$-holomorphic genus zero stable map $\xu=(g_0,F)\colon C\to \PP^1\times M$ of
genus zero representing $[\PP^1\times\mathrm{pt}]+\beta$, with marked points
$q_0,q_\infty\in C$ such that $g_0(q_0)=0$, $g_0(q_\infty)=\infty$.

Since $g_0$ has degree one, $C$ has a unique \emph{principal component}
$C_0$ on which $g_0$ is an isomorphism. On every other component $g_0$ is
constant and $F$ is $J$-holomorphic.  The \emph{bubbling points} are
the points $r\in\PP^1$ for which $g_0^{-1}(r)$ is not a single point.
Denote their finite set by $R(\xu)$. For $r\in R(\xu)$ let
$B_r\in H_2(M;\Z)$ be the class of $F|_{g_0^{-1}(r)}$. 
\end{definition}

\subsection{The Uhlenbeck compactification}
Instead of remembering the bubble trees attatched at the points of 
$R(\mathbf{u})$ in the stable graph, we can collapse the bubbles
and just remember $R(\mathbf{u})$ and the homology classes $B_r$. 
This gives a smaller compacitifcation of moduli spaces of pseudoholomorphic maps.

\begin{definition}[Uhlenbeck compactification]\label{def:uhl}
Write $v=F\circ(g_0|_{C_0})^{-1}$ for the principal map.
In $\btM_{\beta, N}$ identify two points precisely when they give the same tuple
\begin{equation}\label{eq:retained}
   \hat{v} = \left(w,\ v,\ \{(r,B_r):r\in R(\xu)\},\
                F(q_0),\ F(q_\infty)\right).
\end{equation}
We will call $v$ the \emph{principal map} of $\hat{v}$, and write
$R(\hat{v}) = R(\xu)$ for the bubbling locus. 
Give the resulting space $\htM_{\beta, N}$ the quotient topology.
The Uhlenbeck compactification of $\cM_{\beta, N}$ is
$\hM_{\beta, N}=\htM_{\beta, N}/C_p$. The Uhlenbeck compactification is Hausdorrf because
the equivalence relation defined above is closed by a standard 
Gromov-compactness argument. Write $\cS_{\beta, N}$
for its bubbling locus.
\end{definition}

\begin{remark}
The Uhlenbeck compactification remembers the marked values
$F(q_0)$ and $F(q_\infty)$ of the original stable map even when
the marked points lie on bubbles. In particular, it may happen that
$F(q_0)\notin v(\PP^1)$.
\end{remark}

The map
\begin{equation}\label{eq:outer}
 f_\beta=(\pi,\ev_0,\ev_\infty):\hM_{\beta, N}\longrightarrow
 Y=BC_p^N\times M\times M,\qquad
 [w,\xu]\longmapsto([w],F(q_0),F(q_\infty))
\end{equation}
is continuous since all three maps are continuous on stable graphs
and constant on the equivalence classes. Thus $\pi$ remembers only
the Borel parameter $[w]$, and $\ev_0,\ev_\infty$ remember the two actual
marked values, even if they lie on bubbles. In contrast, on the
lifted space we use the principal evaluation
\[
 e_z:\cU_z\to M,\qquad e_z(w,\xu)=v(z),\qquad
 \cU_z=\{(w,\xu):z\notin R(\xu)\}\subset\htM_{\beta, N} .
\]
We use this map only on $\cU_z$, where it is continuous. At the
poles it agrees there with the corresponding marked evaluation.

\begin{proposition}\label{p:uhl}
The space $\hM_{\beta, N}$ is compact and metrisable, with open subset
$\hM_{\beta, N}\setminus \cS_{\beta, N}=\cM_{\beta, N}$. For generic data,
\[
                  \dim \cS_{\beta, N}\le D(\beta)-2
\]
in covering dimension. Here $\dim S\le l$ for a nonempty compact
metric space $S$ means that every finite open cover has an open
refinement in which no point belongs to more than $l+1$ sets.
For a generic path of perturbations
joining generic data the corresponding bound on the bubbling locus
is $D(\beta)-1$.
For the preimage of the moduli space over an $i$-dimensional cell in $EC_p^N$ the same bound
uses $i$ in place of $s$. 
\end{proposition}

\begin{proof}
  This is directly analogous to the standard argument showing that 
  evaluation maps with domain $\cM_{\beta, N}$ give pseudocycles. Indeed,
  the part of the bubbling locus where there are $k$ bubbling points 
  is a subspace of
  \[ \widetilde{\cM}_{\beta - \sum_i \beta'_i, N} \times \operatorname{Conf}_k(\PP^1) \times M^2\]
  which is contained in a finite union of images of transverse fiber products of spaces like $\cM_{\beta', N}$, 
  $\beta' = \beta - \sum_i \beta'_i$,
  with $\omega(\beta') < \omega(\beta)$, over evaluation maps at points $r_i$, $i=1, \ldots, k$,
  with evaluation maps $\mathcal{T}_i \to M$, $i=1, \ldots, k$ from moduli spaces
  of simple stable maps with one marked point with total homology class $\beta''_i$ (with $\omega(\beta''_i) \leq \omega(\beta'_i)$ since this
  comes from looking at the simple stable maps underlying potentially nonstimple stable trees bubbling off the main component in the stable map 
  compactification) when the corresponding marked point is 
  not one of $0, \infty$, and possibly as well
  with fiber products over evaluations at $0$ or $\infty$ in $\cM_{\beta'_i, N}$ with evaluation maps from
  simple trees $\mathcal{T}_j \to M$, $j\in \{0, \infty\}$ at one of the marked points of the tree. 
  Finiteness of the union follows from the condition that
  \[ (C + \omega(\beta')) + \sum_{i=1}^k \omega(\beta''_i) \leq C + \omega(\beta). \]
  where the extra constant $C$ comes from the taming form on the target $\P^1 \times M$. 
  The fact that energy of bubbles is lower bounded gives a bound on the maximum $k$ that can occur.
  Thus the standard argument bounding dimensions of these fiber products applies
  and shows that they are all codimension $2$ relative to the expected dimension of $\cM_{\beta, N}$. 
\end{proof}

\begin{remark}
  \label{rk:extra-dimension-bound}
  In fact, the above argument gives that the bubbling locus with $k$ bubbles is at least codimension $2k$. Moreover,
  prescribing the position of any of these bubbling points away from \(0\) and \(\infty\) increases this lower bound by two for each prescribed point.
\end{remark}

\section{Extending the trace line across the Uhlenbeck compactification}\label{sec:line}\label{sec:graphs}

The discussion in the introduction explains the definition of the trace line
\[ \mathcal{L}_a \to \widetilde{\cM}_{\beta, N}. \]
We now explain how to extend it to a line bundle over $\htM_{\beta, N}$ and descend to $\hM_{\beta, N}$.

\subsection{Choosing the primitive}
Write $\nu$ for the Fubini--Study form of total area one, denoted by $\eta$ in the introduction.
Recall that the fiber of $\mathcal{L}_a$ over $v$ is the space of global flat sections of
$v^*L_b \tensor \mathcal{O}(-m)$ tensored with $\chi^{a+m}$, where $m = \int v^*\rho$
is the degree of $v^*L_b$ and $-2\pi i \rho$ is the curvature of $L_b$.
The tensor product connection $\Grad$ has curvature $-2\pi i(v^*\rho-m\nu)$.
We obtain the flat connection $\Grad'$ by adding the $1$-form
$2\pi i\alpha_\eta$ with $\eta=v^*\rho-m\nu$, as in the following lemma.

\begin{lemma}\label{lem:green}
  For a smooth $2$-form $\eta$ on $\PP^1$, write $G\eta$ for the
  unique smooth $2$-form solving the normalised Poisson equation
  \begin{equation}
    \label{eq:poisson}
    \Delta G\eta = \eta - \left(\int\eta\right)\nu,\qquad \int G\eta=0.
  \end{equation}
  The assignment
  \[ \eta \mapsto \alpha_\eta = d^*G\eta \]
  is $SO(3)$-equivariant and gives a smooth primitive of $\eta$ whenever $\int\eta=0$.
\end{lemma}
\begin{proof}
  This follows immediately from standard regularity and uniqueness properties of the Poisson equation and the fact that
  $\Delta = dd^* + d^* d = dd^*$ on $2$-forms. The $SO(3)$-equivariance follows from $SO(3)$-equivariance of the equation and uniqueness
  of solutions.
\end{proof}
The operator $G$ above is the \emph{Green operator}: it is the operator which inverts the Laplacian on the $L^2$-orthogonal complement of the harmonic $2$-forms,
and sends harmonic $2$-forms to zero. It can be given an explicit formula on the $2$-sphere, but we will not need this formula here. We instead recall
some basic theory. Let $H^2_0(\PP^1)$ be the Sobolev space of mean-zero $H^2$ functions on $\PP^1$.
The Laplacian $d^*d$ on functions gives a bounded isomorphism
\[ \Delta: H^2_0(\PP^1) \to L^2_0(\PP^1) \]
where $L^2_0(\PP^1)$ denotes $L^2$ functions of mean zero. Writing $G$ for the inverse of this operator, by Sobolev embedding, the composition
\[ G: L^2_0(\PP^1) \to H^2_0(\PP^1) \to C^0(\PP^1) \]
is a compact operator. Thus the adjoint 
\begin{equation}
  \label{eq:green-operator} G^*: C^0(\PP^1)^* \to L^2_0(\PP^1) 
\end{equation}
of this operator is also compact. Recall that the space of bounded linear
functionals $C^0(\PP^1)^*$ is the same as the space of finite signed Radon measures on $\PP^1$. For
$\eta \in C^0(\PP^1)^*$, write $\int f \eta = \eta(f)$. Thus $G^*\eta$ solves the Poisson equation
\[ \Delta\bigl((G^*\eta)\nu\bigr) = \eta - \left( \int \eta \right) \nu\]
for any bounded linear functional on continuous functions in the sense of distributions: for any smooth test function $\phi$,
we have 
\[ \int (G^*\eta) \Delta \phi \nu = \int G(\Delta \phi) \eta = \int_{\PP^1} \left( \phi - \int \phi \nu\right) \eta = \int \phi \eta - \left(\int \eta \right) \int \phi \nu.
\]
The difference of two mean-zero solutions is harmonic, hence smooth by
elliptic regularity and constant by the maximum principle. Its mean is
zero, so the solutions agree. Since weak-* convergent sequences are bounded
and $G^*$ is compact, weak-* convergence of $\mu_i$ to $\mu$ implies
convergence of $G^*\mu_i$ to $G^*\mu$ in $L^2(\PP^1)$
\cite[Proposition~3.13(iii) and Theorem~6.4]{Brezis}.

\begin{remark}
The delta function $\delta_z$ at $z \in \PP^1$ is an element of $C^0(\PP^1)^*$, and the solution $G_z$
to the equation 
\[ \Delta(G_z\nu)=\delta_z-\nu,\qquad \int G_z\nu=0 \]
is called the Green function; the quantity $G_z$ is determined by $G_0$ through $SO(3)$-equivariance, and $G_0$ can be verified to be in $W^{1, p}$ for all $1 \leq p < 2$.
An explicit formula for $G_z$ can be found in \cite[p.~11]{BCCR}. For smooth $\eta$, the solution to \eqref{eq:poisson} is simply
\[ G\eta = (\int G_z \eta(z)) \nu \]
by linearity of the Poisson equation.
\end{remark}

\begin{remark}
  The $SO(3)$-equivariance of the choice of $\alpha_\eta$, together with the chosen lift of the $C_p$-action to $\mathcal O(-m)$, shows that the trace line on $\widetilde{\cM}_{\beta, N}$ descends
  to the quotient $\cM_{\beta, N}$.
\end{remark}

\subsection{Extending the line bundle}
Suppose we have a sequence of unbubbled maps $\hat{v}_i$ in $\htM_{\beta, N}$ with principal maps
$v_i$, converging to a bubbled map $\hat{v}$ with principal map $v$. A short Gromov compactness
argument shows that for any continuous test function $\phi: \PP^1 \to \R$, we have
\[ \lim_{i \to \infty} \int \phi v_i^*\rho = \int \phi v^*\rho + \sum_{r \in R(\hat{v})} b(B_r) \phi(r).\]
Indeed, the projection to $\PP^1$ is constant on each tree, so the tree
at $r$ contributes its total degree against $b$ multiplied by $\phi(r)$.
This is exactly the statement that
\[ v_i^*\rho \overset{*}{\rightharpoonup} v^*\rho + \sum_{r \in R(\hat{v})} b(B_r) \delta_r \text{ in } C^0(\PP^1)^*. \]
To any element $\hat{v}$ of the lifted Uhlenbeck compactification, assign
\[ \eta_{\hat{v}} = v^*\rho + \sum_{r \in R(\hat{v})} b(B_r) \delta_r. \]
A similar Gromov compactness argument shows that the assignment 
\[ \hat{v} \mapsto \eta_{\hat{v}}\] 
gives a continuous map from the lifted Uhlenbeck compactification to $C^0(\PP^1)^*$ with its weak-* topology.
We use this observation to make sense of the extension of the trace line to the entire Uhlenbeck compactification.

Given an element $\hat{v}$ of the lifted Uhlenbeck compactification, we correct the induced connection on
$v^*L_b \tensor \mathcal{O}(-m)$, where now 
\[ m = \int \eta_{\hat v} = \int v^*\rho + \sum_{r\in R(\hat v)} b(B_r), \]
by adding to the tensor product connection $\Grad$ the distributional
$1$-form $2\pi i\alpha_{\eta_{\hat v}}$, where
\[
  \alpha_{\eta_{\hat v}}=d^*\bigl((G^*\eta_{\hat v})\nu\bigr).
\]
Since $\eta_{\hat v}$ is smooth away from $R(\hat v)$, interior elliptic
regularity gives a smooth connection $\Grad'$ there. Its flatness
follows from the following elementary calculation. On two-forms
$dd^*=\Delta$, so the Poisson equation gives
\[
  d\alpha_{\eta_{\hat v}}
  =\Delta\bigl((G^*\eta_{\hat v})\nu\bigr)
  =\eta_{\hat v}-m\nu.
\]
Thus on $\PP^1\setminus R(\hat v)$ we have
\[
  F_{\Grad'}=F_{\Grad}+2\pi i\,d\alpha_{\eta_{\hat v}}
  =-2\pi i(v^*\rho-m\nu)+2\pi i(v^*\rho-m\nu)=0.
\]
Moreover, the holonomy of the connection around the punctures $R(\hat{v})$ is
trivial.
Choose a disc $U$ about $r$ containing no other bubbling point.
In a smooth unitary frame over $U$ write $\Grad'=d+A$. The same
curvature calculation on all of $U$ gives, in the sense of distributions,
\[
  dA=2\pi i\,b(B_r)\delta_r.
\]
Choose a smooth function $\chi$ compactly supported in $U$ and equal
to one near a smaller closed disc $B$ about $r$. Since $A$ is smooth
on the support of $d\chi$ and closed away from $r$, the definition of
the distributional derivative and Stokes' theorem give
\[
  2\pi i\,b(B_r)
  =\langle dA,\chi\rangle
  =\langle A,d\chi\rangle
  =-\int_{U\setminus B}d(\chi A)
  =\oint_{\partial B} A,
\]
where $\partial B$ is oriented as the boundary of $B$. Thus the
holonomy around $\partial B$ is
\[
  \exp\left(-\oint_{\partial B}A\right)
  =\exp\bigl(-2\pi i\,b(B_r)\bigr)=1
\]
since $b(B_r)$ is an integer.

\begin{definition}\label{def:La}
It thus makes sense to define
\[ \mathcal{L}_{\hat{v}} \]
as the space of global flat sections of the above line bundle on $\PP^1\setminus R(\hat v)$.
\end{definition}
Moreover, for any $z \in \PP^1$ such that $z \notin R(\hat{v})$, one still has an isomorphism
\begin{equation}
  \label{eq:evaluation-id}
  \mathcal{L}_{\hat{v}} \simeq (L_b)_{v(z)} \tensor \mathcal{O}(-m)_z.
\end{equation}
Thinking of $\mathcal{L}_{\hat{v}}$ as the fibers of a line bundle, we
define the topology on the total space to be such that the identifications \eqref{eq:evaluation-id}
are continuous identifications of bundles over the open set $\cU_z$ where
$z \notin R(\hat{v})$, for all $z \in \PP^1$. For different $z \neq z'$, transition functions between these charts are
simply given by parallel transport with respect to the induced flat connection along any path from $z$ to $z'$ avoiding $R(\hat v)$;
in particular, they are linear. To see continuity, note that 
by Gromov convergence, if $\hat{v}_i \to \hat{v}$ in the Uhlenbeck compactification,
 the inhomogeneous terms in the Poisson equation converge smoothly on compact subsets away from the limiting 
bubbling points. Together with the \(L^2\) convergence established above, 
interior elliptic regularity therefore gives smooth convergence of the corrected connections 
on such subsets. In particular, parallel transport along any fixed such path varies continuously.

We define
\[ \mathcal{L}_a = \mathcal{L} \tensor \chi^{m+a}. \]
\begin{proposition}\label{thm:line}
The bundles $\mathcal L_a$ are $C_p$-equivariant on $\htM_{\beta,N}$ and descend to
$\hM_{\beta,N}$. On $\cU_z$ we have
\begin{equation}\label{eq:eval-line}
 \mathcal L_a|_{\cU_z}\simeq e_z^*L_b\tensor\mathcal O(-m)_z\tensor\chi^{m+a}.
\end{equation}
\end{proposition}
\begin{proof}
The $SO(3)$-equivariance of the correction and the chosen lift to $\mathcal O(-m)$
intertwine evaluation at $z$ with evaluation at $gz$ for $g\in C_p$.
The action on the Borel parameter is free, so the bundles descend.
\end{proof}

\begin{remark}
 The isomorphisms \eqref{eq:eval-line} are continuous in $z$ so long as $z$ avoids the
 bubbling locus $R(\hat{v})$, by the same argument; that is, they give continuous isomorphisms over
 \[ \{(z,\hat{v})\in \PP^1\times\htM_{\beta,N} : z\notin R(\hat{v})\}. \]

\end{remark}
%
\section{The first Chern class of the trace line gives the quantum connection}\label{sec:kernels}
We define the operation associated to a trace line by integrating
its first Chern class against insertions at $0$ and $\infty$.
We will show that this gives the quantum differential operator $D_b$.
For the application to the quantum Steenrod operation we will define analogous operations
for arbitrary direct sums of character twists of the trace line.

\subsection{Integration on the compactification}
Proposition~\ref{p:uhl} allows us to integrate on $\hM_{\beta,N}$
as follows. Let $X$ be compact metrisable of covering dimension $d$, let $S$ be closed of covering
dimension at most $d-2$, and suppose that $X\setminus S$ is an
oriented $d$-manifold without boundary. Writing $i: S \to X$ and
$j: U = X \setminus S \to X$ for the inclusions, there is a canonical short exact sequence of sheaves
\[ 0 \to j_!\F_p \to \F_p \to i_*\F_p \to 0 \]
on $X$. Let $p:X\to\mathrm{pt}$ be the map to a point.
Since $X$ is compact and $j_!$ is exact, for any sheaf $\mathcal F$ on $U$ we have
\[ R\Gamma_c(U;\mathcal F)
=R(p\circ j)_!\mathcal F
\cong Rp_!Rj_!\mathcal F
=Rp_*j_!\mathcal F=R\Gamma(X;j_!\mathcal F).
\]
Writing
\[ \chH^k(X,S) \cong H_c^k(U;\F_p) \cong H^k(X;j_!\F_p), \]
we obtain the long exact sequence
\[
\cdots\to \chH^{k-1}(S)
\to \chH^k(X,S)
\to \chH^k(X)
\to \chH^k(S)\to\cdots.
\]
We define $\int_X$ by
\begin{equation}\label{eq:int}
 \chH^d(X)\ \xleftarrow{\ \cong\ }\ \chH^d(X,S)
       \ \cong\ H_c^d(X\setminus S)
       \ \xrightarrow{\ \int_{X\setminus S}\ }\ \F_p .
\end{equation}
Here $\chH^*$ denotes \v Cech cohomology with coefficients in the constant
sheaf $\F_p$, which agrees here with sheaf cohomology \cite{Bre,Sp}.
The first isomorphism in \eqref{eq:int} follows from the long exact sequence above,
since $\chH^{d-1}(S)=\chH^d(S)=0$ by the covering dimension bound.
Thus a top-dimensional cohomology class on $X$ lifts canonically to
a compactly supported class on $X\setminus S$, and integration pairs
this lift with the Borel--Moore fundamental class of $X\setminus S$.

In particular, let $W\to[0,1]$ be a compact metrisable space with closed exceptional set $A$ of
dimension at most $d-1$ such that $W\setminus A$ is an oriented
$(d+1)$-manifold with oriented boundary $X_1^\circ\sqcup
(-X_0^\circ)$, where $X_i$ are closed in $W$, $S_i=X_i\cap A$ and
$X_i^\circ=X_i\setminus S_i$. Suppose the pairs $(X_i,S_i)$ satisfy
the preceding conditions. Given any $\eta\in\chH^d(W)$, the long exact
sequence above lets us choose \emph{some}
lift in $\chH^d(W,A)$. Its restrictions to $(X_i,S_i)$ are then the
unique lifts used in \eqref{eq:int}. Since the boundary of the relative
Borel--Moore fundamental class of $W\setminus A$ is
$[X_1^\circ]-[X_0^\circ]$, pairing with the lift gives
\begin{equation}\label{eq:interval}
                 \int_{X_1}\eta|_{X_1}=\int_{X_0}\eta|_{X_0}.
\end{equation}

\subsection{The operation associated to a list of characters}
Define the line bundles
\[
    \mathcal{L}_{a,j}=(\cL_a\otimes\chi^j)/C_p
          \longrightarrow \hM_{\beta, N}.
\]

Recall that the generator $g$ of $C_p$ acts by $\zeta=e^{2\pi i/p}$
on $EC_p^N$ and by $\chi(g)=\zeta^{-1}$ on the domain coordinate.
Thus $[w,h]\mapsto hw$ identifies $L_\chi=EC_p^N\times_{C_p}\chi$
with the pullback of the tautological line from $\mathbb{CP}^N$.
In particular $u=c_1(L_\chi)$ is minus the hyperplane class pulled
back to $BC_p^N$, with the same convention as in \cite{seidel-connection-on-hamiltonian-floer-homology}.
We have
\[
 \mathcal{L}_{a,j}\cong\mathcal{L}_{0,0}\otimes(\pi^*L_\chi)^{\otimes(a+j)},
 \qquad c_1(\mathcal{L}_{a,j})=c_1(\mathcal{L}_{0,0})+(a+j)\pi^*u.
\]

For an ordered list $I=(j_1,\ldots,j_r)$ of integers, allowing
repetitions, take the direct sum and its mod-$p$ Euler class
\[
   \mathcal{L}_{a,I}=\bigoplus_{\ell=1}^r \mathcal{L}_{a,j_\ell},
   \qquad e(\mathcal{L}_{a,I})=
        \prod_{\ell=1}^r c_1(\mathcal{L}_{a,j_\ell}).
\]

Both marked evaluations retain the Borel parameter, giving maps
\[
 F_0=(\pi,\ev_0),\qquad F_\infty=(\pi,\ev_\infty)
 \colon\hM_{\beta,N}\longrightarrow BC_p^N\times M .
\]

\begin{definition}\label{def:operation}
For homogeneous $x\in H^*(BC_p^N\times M;\F_p)$ define $T_{I,a,\beta}(x)$ by the pairings
\begin{equation}\label{eq:pushforward}
 \boxed{\displaystyle
 \int_{BC_p^N\times M} T_{I,a,\beta}(x)\smile y
 =\int_{\hM_{\beta,N}}e(\mathcal{L}_{a,I})\smile F_0^*x\smile F_\infty^*y .}
\end{equation}
Here $y$ ranges over classes of degree $D(\beta)-2r-|x|$.
\end{definition}

By Poincar\'e duality on $BC_p^N\times M$ this determines a unique class of
degree $|x|+2r-2c_1(\beta)$. The dimension
bound in Proposition~\ref{p:uhl} allows us to apply the interval
formula \eqref{eq:interval}, showing that the operators are independent of the choice of perturbation data
$K$ satisfying the earlier transversality conditions.

We set
\begin{equation}\label{eq:T}
        T_I(Q^\gamma x)=\sum_{\beta\in\Gamma}Q^{\gamma+\beta}
                  T_{I,b(\gamma),\beta}(x),
          \qquad x\in H^*(BC_p^N\times M;\F_p).
\end{equation}
This operator has degree $2r$ and is linear over the Borel
coefficients. The dependence on $b(\gamma)$ can prevent
$\Lambda$-linearity.

\subsection{Computing the pairings by incidence with cycles}\label{sec:cycles}\label{app:incidence}
We now show that this definition of $T_I$ is equivalent to a definition given
in terms of pseudocycles. Thus, this extra complexity may seem unnecessary. However,
the cohomological formulation allows us to simplify the argument in
Section~\ref{sec:comp} (see Remark~\ref{rk:why-euler-classes}).

Write $Y=BC_p^N\times M \times M$ and let $p_0,p_\infty:Y\to BC_p^N\times M$ retain
the first or second copy of $M$. Thus $F_j=p_j\circ f_\beta$ for the
joint evaluation $f_\beta$ of \eqref{eq:outer}.

\begin{definition}[Cycles and their supports]\label{def:cycles}
A smooth singular $d$-cycle in a manifold $T$ is a finite sum
\[
         A=\sum_\nu c_\nu a_\nu,\qquad
         c_\nu\in\F_p,\quad a_\nu:\Delta^d\longrightarrow T,
         \qquad \sum_\nu c_\nu\partial a_\nu=0 .
\]
Here $\Delta^d$ is the standard oriented simplex. Each map extends
smoothly to a neighbourhood in its affine span. The boundary is
the alternating sum of restrictions to the ordered faces. The
support is the union of the images with nonzero coefficient.
Identifying faces with the same parametrisation gives a $\Delta$-complex,
also denoted by $A$, and a map $a_A\colon A\to T$. The weighted sum
of the oriented top simplices defines $[A]\in H_d(A;\F_p)$.
\end{definition}

Every homology class admits such a representative by smoothing
simplices relative to their faces. For homogeneous $x,y\in H^*(M;\F_p)$,
choose cycles $A_-,A_+$ Poincar\'e dual to $x,y$, respectively,
with the conventions
\[
 \int_{A_-}\eta=\int_M x\smile\eta,\qquad
 \int_{A_+}\psi=\int_M\psi\smile y .
\]
Let $A_{BC_p,i}$ represent a generator of $H_i(BC_p^N;\F_p)$.

Write $d_-=2n-|x|$, $d_+=2n-|y|$ and
\begin{equation}\label{eq:h}
  h=d_-+d_+-2n+2c_1(\beta).
\end{equation}
Let $A=A_{BC_p,i}\times A_-\times A_+$ and write
\[a=a_{BC_p,i}\times a_-\times a_+\] for the product of the cycle maps.
Our first claim is that for generic representatives the solution set of
\begin{equation}\label{eq:incidence}
 \hat v\in\hM_{\beta,N},\qquad z=(s_B,s_-,s_+)\in A,\qquad
 f_\beta(\hat v)=a(z)
\end{equation}
is a manifold of the expected dimension $h+i$ for unbubbled $\hat v$
on each open top cell, and the bubbled locus has covering dimension
at most $h+i-2$. Indeed, by postcomposing the three cycle maps
independently with generic small diffeomorphisms of their respective
targets, we achieve transversality on every open face to the evaluation
maps on the families in the proof of Proposition~\ref{p:uhl}.
The dimension bound follows by subtracting $\dim Y$ from the sum of
the dimensions of each family and face. It also holds after forgetting
$z$, since on each fixed type the projection to the retained coordinates
\eqref{eq:retained} is smooth.

\begin{lemma}\label{lem:choose-section}
Let $X$ be compact Hausdorff of covering dimension $d$, with $X\setminus S$ a $d$-dimensional smooth
manifold and $S$ a closed subset of covering dimension at most $d-2$. Let $f:X\to Y$ be continuous and smooth on
$X^\circ=X\setminus S$, and let $E$ be a complex vector bundle of
rank $r$ on $X$, smooth on $X^\circ$. Let $a:A\to Y$ be a smooth singular
cycle of even complementary dimension $q=\dim Y-d+2r$. Suppose $f|_{X^\circ}$ is transverse to $a$ on
every face and
\[
 \dim\bigl(S\cap f^{-1}(a(A))\bigr)\le 2r-2
\]
in covering dimension. Then there exists a continuous section $\sigma$
of $E$ over $X$, smooth on $X^\circ$, such that the equations
\[
 f(x)=a(z),\qquad \sigma(x)=0
\]
are jointly transverse at every solution, and every solution has
$x\in X^\circ$ and $z$ in the interior of a top cell of $A$.
\end{lemma}
\begin{proof}
Put $B=S\cap f^{-1}(a(A))$. For $r=0$ the dimension bound
forces $B$ to be empty and the zero section suffices. Suppose $r>0$.
Recall that a compact Hausdorff space has covering dimension at most $n$
if and only if every continuous map from a closed subset to $S^n$
extends over the whole space \cite{Eng}. Take a finite closed cover
of $B$ trivialising $E$ and construct a unit section one set at a time.
In a unitary frame on each new set, the section already defined on
the overlap is a map to $S^{2r-1}$. It extends over the new set
since its dimension is at most $2r-2$.
Extend the resulting section over $B$ to a section of $E$ over $X$ by Tietze
extension in local frames and a partition of unity. On $X^\circ$
we can smooth and perturb it, with errors tending to zero at $S$,
to obtain transversality on the incidence spaces of all faces.
For a face of codimension $k$ the incidence space has dimension
$d+q-k-\dim Y=2r-k$, so proper faces give no zeros.
\end{proof}

\smallskip
\noindent\emph{The signed count.}
Suppose $h+i=2r$, so that
\[
 q=\dim A=i+d_-+d_+=\dim Y-D(\beta)+2r
\]
is even. Write $a_0$ for the input weight to distinguish it from the
cycle map $a$. Applying Lemma~\ref{lem:choose-section} to
\eqref{eq:incidence} with $E=\mathcal{L}_{a_0,I}$, we choose a section
$\sigma$ as in that lemma, so that the equations
\begin{equation}
  \label{eq:signed-count}
 f_\beta(\hat v)=a(z),\qquad \sigma(\hat v)=0
\end{equation}
have only transverse solutions, all lying on the unbubbled locus and in the
interiors of the top cells of $A$. The solution set is compact and
zero-dimensional, hence finite.

In the notation of Lemma~\ref{lem:choose-section}, we assign to each
solution $(x,z)$ the orientation sign of
\[
 T_xX^\circ\oplus T_zA\longrightarrow T_{f(x)}Y\oplus E_x,\qquad
 (\xi,\dot z)\longmapsto
 \bigl(df_x(\xi)-da_z(\dot z),d\sigma_x(\xi)\bigr).
\]
Here $T_zA$ is the tangent space to the interior of the top cell
containing $z$.

The following lemma shows that our integral is the signed count of
these solutions, weighted by the cell coefficients.

\begin{lemma}\label{lem:tests}
Let $X$ be as in \eqref{eq:int} with $X^\circ=X\setminus S$ smooth of dimension $d$.
Let $f:X\to Y$ be continuous and $E\to X$ a complex vector bundle of rank $r$,
both smooth on $X^\circ$. Let $a:A\to Y$ be a smooth singular
cycle of even dimension $q=\dim Y-d+2r$.
Let $\sigma$ be a continuous section of $E$ on a neighbourhood of $f^{-1}(a(A))$.
Suppose every solution of $f(x)=a(z)$, $\sigma(x)=0$ has $x\in X^\circ$
and $z$ in the interior of a top cell of $A$, and that $\sigma$ is smooth
and the equations are jointly transverse there. Then the sum
of the local signs weighted by the cell
coefficients equals
\[
 \int_X e(E)\smile f^*\operatorname{PD}(a_*[A]) .
\]
\end{lemma}

\begin{proof}
Let $h(x,z)=(a(z),f(x))$.
Choose a basis $e_i$ of $H^q(Y;\F_p)$ and the Poincar\'e dual
basis $e_i^\vee$ of $H^{\dim Y-q}(Y;\F_p)$, so that
$\int_Y e_i\smile e_j^\vee=\delta_{ij}$. By Poincar\'e duality,
\[
 \operatorname{PD}(a_*[A])=\sum_i\langle a^*e_i,[A]\rangle\,e_i^\vee .
\]

Now the K\"unneth decomposition of the diagonal class is
\[
 [\Delta_Y]^\vee
 =\sum_i e_i\boxtimes e_i^\vee
 +\text{terms of other bidegrees}.
\]
Here we have displayed only the component of bidegree $(q,\dim Y-q)$.

Recall that
\[
 h:X\times A\to Y\times Y,\qquad
 h(x,z)=(a(z),f(x)).
\]
Consequently,
\[
 h^*[\Delta_Y]^\vee
 =\sum_i f^*e_i^\vee\boxtimes a^*e_i
 +\text{terms of other bidegrees}.
\]
There is no Koszul sign because $q$ is even.

Multiplying by the Euler class and integrating gives
\begin{equation}\label{eq:test-pairing}
\begin{aligned}
 &\int_{X\times[A]}\pr_{X}^*e(E)\smile h^*[\Delta_Y]^\vee\\
 &\qquad=\sum_i\left(\int_{X}e(E)\smile f^*e_i^\vee\right)
 \langle a^*e_i,[A]\rangle\\
 &\qquad=\int_X e(E)\smile f^*\operatorname{PD}(a_*[A]) .
\end{aligned}
\end{equation}
The other bidegrees disappear because we are pairing the second
factor with a $q$-dimensional cycle.

Multiplying $\sigma$ by a cutoff function supported in its domain
and identically one near $f^{-1}(a(A))$, we may assume that
$\sigma$ is globally defined.

Represent the two classes in the integrand of \eqref{eq:test-pairing}
by pulling back the Thom classes of the zero section of $E$ and
the diagonal along $\sigma\circ\pr_{X}$ and $h$, respectively.
Their relative cup product is supported on
\[
 \{(x,z):f(x)=a(z),\ \sigma(x)=0\}.
\]
By hypothesis this is a compact transverse zero-dimensional
intersection contained in the product of the smooth locus with
the interiors of the top cells of $A$.

By excision, the integral is therefore the sum of the local
intersection numbers, weighted by the coefficients of the
corresponding cells. In oriented coordinates and a local complex
frame of $E$, these are the local degrees of
\[
 (x,z)\longmapsto(f(x)-a(z),\sigma(x)),
\]
which are precisely the signs specified above.
\end{proof}

\begin{remark}\label{rk:extra-incidence}
In the setting of Lemma~\ref{lem:tests}, suppose we are also given a
continuous map $g\colon X\to V$, smooth on $X^\circ$, and a closed
cooriented submanifold $D\subset V$ of codimension $c$.
For $q=\dim Y-d+2r+c$ even, the same argument shows that if we impose
the additional condition $g(x)\in D$ in \eqref{eq:signed-count} and
the resulting system is transverse with all solutions $(x,z)$ satisfying
$x\in X^\circ$ and $z$ in the interior of a top cell of $A$, then the
resulting signed count computes
\[
 \int_X e(E)\smile f^*\operatorname{PD}(a_*[A])\smile g^*[D]^\vee .
\]
\end{remark}

\smallskip
\noindent\emph{The sign for the input.}
For the product cycle above we have
\[
 \operatorname{PD}(a_*[A])=(-1)^{i|x|}p_0^*x\smile
 p_\infty^*\operatorname{PD}\bigl([A_{BC_p,i}]\times\operatorname{PD}^{-1}(y)\bigr) .
\]
Indeed, testing against $\alpha\boxtimes\eta\boxtimes\psi$ on
$Y$, we move $x$ past $\psi$ and $\eta$ to form
$\int_M x\smile\eta$. For a nonzero pairing
$|\eta|+|\psi|\equiv i\bmod 2$ since $q$ is even.
Thus by \eqref{eq:pushforward} and Lemma~\ref{lem:tests},
\begin{equation}\label{eq:incidence-pairing}
 \bigl\langle T_{I,a_0,\beta}(x),[A_{BC_p,i}]\times\operatorname{PD}^{-1}(y)\bigr\rangle
 =(-1)^{i|x|} \#\{\text{ solutions to \eqref{eq:signed-count} }\}.
\end{equation}

\subsection{Restriction of the Borel parameter}\label{app:restriction}
Let $\iota_N\colon BC_p^N\times M\hookrightarrow BC_p^{N+1}\times M$
be the inclusion and write $T_I^{(N)}$ for the operator in \eqref{eq:T}
at level $N$. The operators commute with restriction in the sense that
\[
 \iota_N^*\circ T_I^{(N+1)}=T_I^{(N)}\circ\iota_N^*,
\]
where $\iota_N^*$ acts coefficientwise on Novikov series.
Indeed, choose perturbation data regular at both levels. Testing against
cycles in $BC_p^N\times M$ gives identical incidence problems at the two
levels, since the trace lines restrict to those of the smaller approximation.
Choose a section at level $N$ by Lemma~\ref{lem:choose-section} and extend it to level $N+1$,
smoothly near the solutions. By regularity of the restricted problem,
the linearisation adds only the identity on the complex normal line
of $BC_p^N\subset BC_p^{N+1}$, preserving transversality and signs.
The assertion follows from Lemma~\ref{lem:tests}.
Degree
$i$ stabilises as soon as $2N+1\ge i$. We work degreewise in
$R=H^*(BC_p;\F_p)$ from now on.

\subsection{Nonconstant spheres have no equivariant contribution}
For the operator associated to a single trace line, contributions of
equivariant degree $i$ correspond to incidence problems over $A_{BC_p,i}$.
Recall that $h$ in \eqref{eq:h} is the expected dimension of the incidence
correspondence at a fixed Borel parameter before cutting down by a section
$\sigma$ of the trace line. Computing this coefficient as a count of
solutions to \eqref{eq:signed-count} requires $h+i=2$.
We will see that classes $\beta\ne0$ can contribute only if $h\ge2$,
leaving only $i=0$, i.e.\ the nonequivariant contribution.
If the count is nonzero, taking the perturbations $K\to0$ gives a stable
graph of class $\beta$ with zero perturbation on the principal component
satisfying
\[
 F(q_0)\in A_-,\qquad F(q_\infty)\in A_+.
\]
We will show that this can only happen if $h\geq 2$, i.e. $i=0$.

\begin{lemma}\label{l:tree}
For a connected tree of $J$-holomorphic spheres of class $B\ne0$,
the pairs of values at two marked points lie in a countable union
of smooth images of dimension at most $2n+2c_1(B)-2$.
\end{lemma}
\begin{proof}
Take each distinct nonconstant simple image once. Their intersection
graph is connected, since a chain of constant components records a
common value. Join the images along a spanning tree of this graph.
Choose preimages of the intersections and of the two marked values,
inserting constant components wherever special points coincide.
The resulting simple tree has the same two marked values, even if
these agree. If its nonconstant classes are $\alpha_i$, then
$B=\sum_i m_i\alpha_i$ with $m_i\ge1$. By semipositivity,
$\sum_i c_1(\alpha_i)\le c_1(B)$. The estimate follows from
\eqref{eq:treedim} with two marks, applied to each of the countably
many types.
\end{proof}

\begin{lemma}\label{l:twopoint}
Choose $A_-$ and $A_+$ generically and independently. If a stable graph
$(g_0,F)$ of class $\beta\ne0$ for $K=0$ satisfies
$F(q_0)\in A_-$ and $F(q_\infty)\in A_+$, then $h\ge2$.
\end{lemma}
\begin{proof}
Forget $g_0$ and stabilise. Since $\beta\ne0$, the resulting
two-pointed tree still carries both marked values. By
Lemma~\ref{l:tree} the transverse intersections of its possible
pairs of values with $A_-\times A_+$ have dimension at most
\[
 (2n+2c_1(\beta)-2)+d_-+d_+-4n=h-2 .
\]
Nonemptiness gives the assertion.
\end{proof}
We have shown that nonconstant spheres for the operator associated to a single trace line
give no equivariant contributions.
\subsection{Computation of the quantum differential operator}

\begin{proposition}\label{p:one}
For a single label $j$ and for the empty list one has
\[
                  T_{(j)}=D_b+ju,\qquad T_{\emptyset}=\id .
\]
\end{proposition}
\begin{proof}
For constant maps the computation was given in the introduction.
The argument in the preceding subsection shows that nonconstant maps
give no equivariant contributions. For their nonequivariant contribution
we have $i=0$ and $h=2$. By Remark~\ref{rk:extra-dimension-bound},
bubbling at $1$ has expected dimension at most $h-4=-2$.
Thus on the compact incidence space \eqref{eq:incidence} at a fixed
Borel parameter, \eqref{eq:evaluation-id} identifies the trace line
with $e_1^*L_b$ after choosing a lift of the parameter, as in the
computation in the introduction.
\end{proof}

%
\section{The quantum Steenrod operation on one sphere}\label{sec:orbit}

Evaluation along a free orbit gives $p$ copies of the trace line,
permuted cyclically. This is why all characters occur. Indeed, for
$I_p=(0,1,\ldots,p-1)$ the bundle $\mathcal{L}_{a,I_p}$ is the quotient of
\[
  \cL_a\otimes\bigoplus_{j=0}^{p-1}\chi^j
           \ \cong\ \cL_a\otimes\C[C_p].
\]
Tensoring the regular representation by a character permutes its
summands, so the isomorphism class is independent of $a$ and
$T_{I_p}$ is $\Lambda$-linear. We will show directly on this sphere that
\begin{equation}\label{eq:steenrod}
                          T_{I_p}=Q\Sigma_b .
\end{equation}
We use the transverse incidence formulation of the operation of
Seidel and Wilkins \cite[\S\S3--4]{SW}. We specify it here, including
the order of the factors in the count.

\subsection{Quantum Steenrod operation}\label{sec:orbitcount}
Fix $x\in H^*(M;\F_p)$ homogeneous and a spherical class $\beta$.
For $i=2l$ write $r_i=u^l$, and for $i=2l+1$ write $r_i=u^l\theta$.
These classes form a basis of $H^*(BC_p;\F_p)$ also at $p=2$, with
$u=\theta^2$. We put classes from $BC_p$ first. To specify the
coefficient $c_{\beta,i}(x)$ of $Q^\beta r_i$ in $Q\Sigma_b(x)$,
pair it with any $y\in H^*(M;\F_p)$ of complementary degree
\[
                     |y|=2n-|x|-2p+2c_1(\beta)+i .
\]
Take $2N+1\ge i$ and use the cycles and orientations in
Section~\ref{sec:cycles}. Choose $A_{BC_p,i}$ in the class of the projected
cell $\Delta_i$ in Appendix~\ref{app:cells}. Its pairing with
$r_i$ is $(-1)^l$. Use $A_-$ and $A_+$ dual to $x$ and $y$,
respectively. Thus $h+i=2p$.

Choose $z_0=e^{\pi i/p}$ and $z_\ell=g^\ell z_0$ for $0\le \ell<p$.
The set of these points agrees with \cite[(3.2)]{SW}. The order
there is reversed up to cyclic permutation, which gives no sign
for insertions of degree two. We can take $K$ zero near the
points $0,\infty$ and the orbit. Fix a transverse section $\sigma$
of $L_b$, put $Z=\sigma^{-1}(0)$, and choose $K$ generically subject
to this vanishing.

Use this \emph{same} zero set $Z$ at every point of the orbit.
Write $\mathcal N_\beta(A_{BC_p,i},A_-,A_+;Z)$ for the signed count,
with the simplex coefficients of Section~\ref{sec:cycles}, of solutions to
\begin{equation}\label{eq:swincidence}
\begin{aligned}
 [w,v]&\in\cM_{\beta, N},\quad
 (s_B,s_-,s_+)\in\Delta^i\times\Delta^{d_-}\times\Delta^{d_+},\\
 [w]&=a_{BC_p,i}(s_B),\qquad
 v(0)=a_-(s_-),\qquad v(\infty)=a_+(s_+),\\
 v(z_\ell)&\in Z\qquad (0\le \ell<p).
\end{aligned}
\end{equation}
The last row is imposed on a lift $(w,v)$. Changing the lift permutes
conditions of even codimension, preserving the sign.
For generic data the solution set is transverse and finite by the
standard pseudocycle argument in the semipositive setting; we will give an argument below
at the beginning of the proof of Proposition \ref{p:orbit} below.

\begin{definition}[Quantum Steenrod operation for a divisor]\label{def:orbit}
With the choices above, define $c_{\beta,i}(x)$ by the pairings
\begin{equation}\label{eq:swcoeff}
 \int_M c_{\beta,i}(x)\smile y
   =(-1)^{l+i|x|}\mathcal N_\beta(A_{BC_p,i},A_-,A_+;Z).
\end{equation}
Set
\[
       Q\Sigma_b(x)=\sum_{\beta\in\Gamma}Q^\beta
                         \sum_{i\ge0}r_i\,c_{\beta,i}(x)
\]
and extend linearly over $\Lambda$ and $R$. We set a coefficient to
zero if its required output degree is outside $[0,2n]$.
\end{definition}

The two signs in \eqref{eq:swcoeff} come from \eqref{eq:cell}
and from moving the input past the Borel parameter cycle $A_{BC_p,i}$ in
Section~\ref{sec:cycles}, respectively.

\subsection{Extending the orbit of sections}
Away from bubbling at these points, evaluate a parallel section
at each $z_\ell$. Formula~\eqref{eq:eval-line} gives
\[
       \bigoplus_{\ell=0}^{p-1} e_{z_\ell}^*L_b
          \ \cong\ \cL_a\otimes\C[C_p]
\]
on $\bigcap_\ell\cU_{z_\ell}$ upstairs. Indeed, choose a unit vector
in $\mathcal O(-m)_{z_0}\otimes\chi^{m+a}$ and translate it around
the free orbit. The tuple $(\sigma(v(z_\ell)))_\ell$ cuts out the
last row of \eqref{eq:swincidence}. At a bubbling point we will extend
the corresponding entry by zero. The key observation is that the
remaining entries cannot then vanish simultaneously subject to
the first two rows.

\begin{proposition}\label{p:orbit}
With the choices of Section~\ref{sec:orbitcount}, for every input
weight $a$ one has
\[
  \langle T_{I_p,a,\beta}(x),[A_{BC_p,i}]\times[A_+]\rangle
         =(-1)^{i|x|}\mathcal N_\beta(A_{BC_p,i},A_-,A_+;Z).
\]
\end{proposition}
\begin{proof}
Suppose $[w,\hat v]\in\hM_{\beta,N}$ satisfies the first two conditions in \eqref{eq:swincidence}, using the
reatined evaluation values at $0$ and $\infty$ in the Uhlenbeck compacticification. Let $S$ be the set of indices
$\ell$ for which bubbling occurs at $z_\ell$. We will show that if $v(z_\ell)\in Z$ for the remaining
points
$\ell\notin S$ then $[w, \hat{v}]$ cannot exist. Indeed, for generic $K$ the evaluations at these
points not in $S$ evaluations are jointly transverse
to $Z^{p-|S|}$, even when some values coincide. If $S\ne\emptyset$,
each prescribed bubbling point costs four dimensions by
Remark~\ref{rk:extra-dimension-bound}, so the dimension is at most
\begin{equation}\label{eq:root}
  2p-4|S|-2(p-|S|)=-2|S|<0 .
\end{equation}
If $S=\emptyset$, bubbling elsewhere still lowers the dimension by at
least two. Thus the remaining orbit conditions exclude every bubbled point.

On $\cU_{z_0}$ the chosen unit vector turns $\sigma(v(z_0))$
into a bounded section of $\cL_a$. Multiply by a continuous
function on $\htM_{\beta,N}$ which vanishes precisely on the
complement of $\cU_{z_0}$ and equals one near every lift of the
finitely many solutions. Such a function exists by metrisability.
Extension by zero now gives a continuous section $\sigma_0$.
Its translates $\sigma_\ell=g^\ell\cdot\sigma_0$ form an equivariant
tuple for the permutation action. At an incident common zero we
still have $v(z_\ell)\in Z$ at every unbubbled orbit point.
The dimension estimate \eqref{eq:root} and the argument following it
therefore exclude all additional common zeros.

The tuple descends to a section of $\mathcal{L}_{a,I_p}$ by the character
decomposition of $\C[C_p]$. This change of basis takes place over
$\C$ before reduction modulo $p$, so it preserves real orientations.
Near each solution the cutoffs are one and we may use the evaluation
frames. The local signs are exactly those of \eqref{eq:swincidence},
and \eqref{eq:incidence-pairing} gives the formula.
\end{proof}

\begin{proposition}\label{p:steenrod}
For fixed $J$ and $L_b$ the operation of Definition~\ref{def:orbit}
is well defined and satisfies $T_{I_p}=Q\Sigma_b$.
\end{proposition}
\begin{proof}
By Proposition~\ref{p:orbit}, extracting the coefficient of $r_i$
in $T_{I_p,0,\beta}(x)$ amounts to dividing the displayed pairing
by $\langle r_i,[A_{BC_p,i}]\rangle=(-1)^l$. This gives precisely
\eqref{eq:swcoeff}. The pairings \eqref{eq:pushforward} are independent
of the representatives and auxiliary choices and stabilise by
Section~\ref{app:restriction}. The result follows by $\Lambda$-linearity.
Here $J$ and the integral lift of $b$ are fixed. Independence of
these choices follows from Theorem~\ref{t:main} and invariance
of the ordinary three-point invariants.
\end{proof}

%
\section{Splitting the sphere and composing the operators}\label{sec:comp}

We have computed the effect of one line and of all $p$ lines on a
single sphere. To relate the two computations, split the sphere
at a node and put the lines in $I$ on the left and those in $I'$
on the right. A map of class $\beta_L$ on the left changes the
Novikov monomial from $Q^\gamma$ to $Q^{\gamma+\beta_L}$. We will
see the corresponding change of weight on the right by collapsing
the left sphere to the input of the right sphere.

\begin{theorem}\label{t:compose}
For the concatenation $I\sqcup I'$ of two lists,
\begin{equation}\label{eq:comp}
 T_{I\sqcup I',a,\beta}
   =\sum_{\beta_L+\beta_R=\beta}
      T_{I',\,a+b(\beta_L),\,\beta_R}\circ T_{I,a,\beta_L}.
\end{equation}
Consequently $T_{I\sqcup I'}=T_{I'}T_I$.
\end{theorem}

\subsection{Collapsing a component at the input shifts the character}
Let $\hat v$ have principal map $v$ and total degree $m$ against $b$.
Write $D_{\hat v}=\sum_{r\in R(\hat v)}b(B_r)[r]$.
Collapsing a component or tree of degree $e$ to $r$ adds $e[r]$ to
$D_{\hat v}$, hence $e\delta_r$ to $\eta_{\hat v}$. Write
$(\cL_a^{e,r})_{\hat v}$ for the line obtained by using this new
measure and replacing $m$ by $m+e$ in the construction of Section~\ref{sec:line}.

Let $\ell_r$ be the line of parallel sections of $\mathcal O(-1)$
on $\PP^1\setminus\{r\}$ for the connection
$\nabla^{\mathcal O(-1)}+2\pi i\alpha_{\delta_r}$.
By linearity the correction changes by $2\pi i e\alpha_{\delta_r}$.
Tensoring parallel sections therefore gives
\[
  (\cL_a^{e,r})_{\hat v}\cong
  \cL_{\hat v}\otimes\ell_r^{\otimes e}\otimes\chi^{a+m+e}.
\]

\begin{proposition}[Adding degree at $0$ or $\infty$]\label{prop:poles}
With fixed unit vectors in $\ell_0$ and $\ell_\infty$ there are
equivariant identifications of families
\[
 \boxed{\quad
 \cL_a^{e,0}\cong\cL_{a+e},\qquad
 \cL_a^{e,\infty}\cong\cL_a.\quad}
\]
They are continuous for fixed $e$ in the evaluation charts away
from the added point and are multiplicative in $e$.
\end{proposition}
\begin{proof}
The poles are fixed by $C_p$, so the corrections
$\alpha_{\delta_0}$ and $\alpha_{\delta_\infty}$ are invariant.
Evaluation of global sections at the opposite pole gives equivariant isomorphisms
\[
 \ell_0\cong\mathcal O(-1)_\infty\cong\C,\qquad
 \ell_\infty\cong\mathcal O(-1)_0\cong\chi^{-1}
\]
by \eqref{eq:equivariant-o1}. Thus at $0$ the new character is
$\chi^{a+m+e}$, while at $\infty$ the factor $\chi^{-e}$ from
$\ell_\infty^{\otimes e}$ cancels the extra $\chi^e$.
\end{proof}

\subsection{The equivariant degeneration to two spheres}
Take two copies $\PP^1_L,\PP^1_R$ of $\PP^1$. For $0<t\le1$ let
$C_t$ be the graph of $z_R=tz_L$. At $t=0$ let 
\[
 C_0=(\PP^1_L\times\{0\})\cup(\{\infty\}\times \PP^1_R).
\]
In homogeneous coordinates $z_i=Y_i/X_i$ the equation is
$Y_RX_L=tY_LX_R$. Thus this is the restriction of a proper flat
analytic family to a real interval. At its node it has equation
$xy=t$, with $x=1/z_L$, $y=z_R$. The group acts simultaneously
on both projective lines as in Section~\ref{sec:intro}, so $x$
and $y$ have opposite weights. In particular the entire smoothing
parameter is fixed. Mark $(0,0)$ and $(\infty,\infty)$.

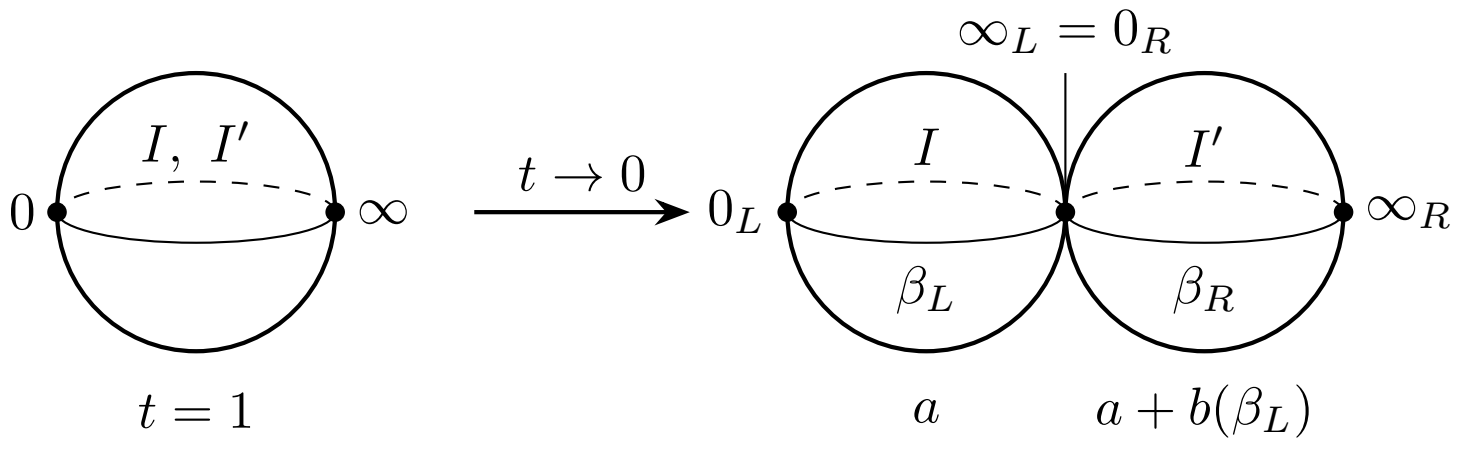
\begin{figure}[ht]
\centering
\begin{tikzpicture}[scale=.92,>=Stealth,thick,font=\small]
\draw (0,0) circle (1);
\draw[thin] (-1,0) arc (180:360:1 and .22);
\draw[thin,dashed] (1,0) arc (0:180:1 and .22);
\fill (-1,0) circle (2pt) node[left] {$0$};
\fill (1,0) circle (2pt) node[right] {$\infty$};
\node at (0,.47) {$I,\ I'$};
\node at (0,-1.43) {$t=1$};
\draw[->] (2,0) -- (3.55,0) node[midway,above] {$t\to0$};
\foreach \x in {5.25,7.25}{
\draw (\x,0) circle (1);
\draw[thin] (\x-1,0) arc (180:360:1 and .22);
\draw[thin,dashed] (\x+1,0) arc (0:180:1 and .22);}
\fill (4.25,0) circle (2pt) node[left] {$0_L$};
\fill (8.25,0) circle (2pt) node[right] {$\infty_R$};
\fill (6.25,0) circle (2pt);
\draw[thin] (6.25,.08) -- (6.25,1.0) node[above] {$\infty_L=0_R$};
\node at (5.25,.47) {$I$}; \node at (7.25,.47) {$I'$};
\node at (5.25,-.56) {$\beta_L$}; \node at (7.25,-.56) {$\beta_R$};
\node at (5.25,-1.43) {$a$}; \node at (7.25,-1.43) {$a+b(\beta_L)$};
\end{tikzpicture}
\caption{The two lists and their input weights. Projection to
$\PP^1_R$ collapses the entire left sphere to $0_R$. The labels $I,I'$
specify which projection defines each line bundle.}
\label{fig:split}
\end{figure}

For $t>0$ both projections are isomorphisms and at $t=1$ they
agree. We will use the left projection for the lines in $I$ and
the right projection for those in $I'$ throughout the deformation.

\subsection{The family of maps and its compactification}\label{app:compsign}

Choose a smooth equivariant family of antilinear maps
\[
 K^{\rm amb}_w(z_L,z_R,x):
 T_{z_L}\PP^1_L\oplus T_{z_R}\PP^1_R\longrightarrow T_xM
\]
vanishing near $(\infty_L,0_R)\times M$. Restricting to the tangent
spaces of $C_t$ for $t>0$ and of the two axes at $t=0$ gives
$K^t_w,K^L_w,K^R_w$, respectively. By invariance of \eqref{eq:pushforward}
we are free to change the perturbation used in \eqref{eq:swincidence}.
In particular we can vary $K^L_w$ and $K^R_w$ independently away
from the node.

\smallskip
\noindent\emph{The family without bubbles.}
For $t>0$ let $\cW_t$ be the space of pairs $(w,v)$ modulo $C_p$ with
\[
 w\in EC_p^N,\qquad v:C_t\to M,\qquad
 \dbar_Jv=K^t_w(\cdot,v),\qquad v_*[C_t]=\beta.
\]
At $t=0$ a map on $C_0$ consists of maps $v_L,v_R$ on the two axes
satisfying
\[
 \dbar_Jv_L=K^L_w(\cdot,v_L),\qquad
 \dbar_Jv_R=K^R_w(\cdot,v_R),\qquad
 v_L(\infty_L)=v_R(0_R).
\]
Use the same $w$ on both sides and divide by $C_p$ once. In the notation
of \eqref{eq:principal}, with superscripts $L$ and $R$ indicating
the two perturbations, we have
\begin{equation}\label{eq:match}
 \cW_0=\coprod_{\beta_L+\beta_R=\beta}\cW_{\beta_L,\beta_R},\qquad
 \cW_{\beta_L,\beta_R}=
 \cM_{\beta_L, N}^L\times_{BC_p^N\times M}\cM_{\beta_R, N}^R.
\end{equation}
The maps to the common target are $(\pi,\ev_\infty)$ and $(\pi,\ev_0)$.
There is a unique way to identify the two lifts of the Borel parameter
because $C_p$ acts freely on $EC_p^N$. Thus no factor $p$ occurs.

We orient the transverse fibre product in \eqref{eq:match} so that
its tangent directions followed by the normal directions to the
diagonal give the product orientation. At a point $(y,y)$ of the
diagonal $\Delta$ in $(BC_p^N\times M)^2$, the tangent space to
$\Delta$ consists of the pairs $(v,v)$. Thus the surjective map
$(v_1,v_2)\mapsto v_2-v_1$ has kernel $T_{(y,y)}\Delta$ and induces
the isomorphism
\[
 N_{(y,y)}\Delta
 =\frac{T_y(BC_p^N\times M)\oplus T_y(BC_p^N\times M)}
        {T_{(y,y)}\Delta}
 \xrightarrow{\ \sim\ } T_y(BC_p^N\times M),\qquad
 [(v_1,v_2)]\longmapsto v_2-v_1 .
\]
We use this isomorphism to orient the normal space. This gives the
usual orientation on the diagonal. 

The fibre product orientation agrees with the orientation obtained by
treating the two spheres as a single Fredholm problem with a common
Borel parameter. Write $S=T_{[w]}BC_p^N$, $x=v_L(\infty)=v_R(0)$,
and let $D_L,D_R$ be the linearised sphere operators with $w$ fixed.
The determinant lines are
\[
\begin{aligned}
 \text{Product}\quad&
 (\det S\otimes\det D_L)\otimes(\det S\otimes\det D_R)\\
 &\cong \det S\otimes\det S\otimes\det D_L\otimes\det D_R,\\
 \text{After matching Borel  parameters}\quad&
 \det S\otimes\det D_L\otimes\det D_R,\\
 \text{After matching at the node}\quad&
 \det S\otimes\det D_L\otimes\det D_R\otimes(\det T_xM)^*.
\end{aligned}
\]
Moving $\det S$ across does not introduce a sign since indices of Fredholm problems associated to 
holomorphic maps from a sphere are always even.

Let $\cW=\bigcup_{0\le t\le1}\{t\}\times \cW_t$, with the Gromov
topology on the graphs in $\PP^1_L\times \PP^1_R\times M$ and the quotient
topology for the action of $C_p$. In particular, convergence to a
point of $\cW_0$ means, after choosing lifts, convergence of $w$,
smooth convergence on compact subsets of the two punctured axes
in their respective coordinates, and no loss of energy at the node.

\begin{proposition}[Gluing at the prescribed node]\label{p:gluing}
For generic ambient perturbations, $\cW$ is an oriented topological
manifold of dimension $D(\beta)+1$ with oriented boundary
$\cW_1\sqcup(-\cW_0)$. For every $z=[w,v_L,v_R]\in \cW_0$ there are a
neighbourhood $U$ of $z$ in $\cW_0$, a number $\epsilon>0$ and a
homeomorphism onto a neighbourhood of $(0,z)$ in $\cW$,
\[
 \mathcal G:[0,\epsilon)\times U\longrightarrow \cW,\qquad
 \mathcal G(0,z')=(0,z'),\qquad
 \mathcal G(t,z')\in\{t\}\times \cW_t .
\]
The chart preserves the orientation given by $t$ first and then
the fibre product orientation on $U$.
\end{proposition}

Appendix~\ref{app:linear} spells out the regularity condition for the
nodal problem with varying Borel parameter,
and Appendix~\ref{app:swami} proves the chart assertion.
With the common Borel parameter first, the standard gluing isomorphism
of determinant lines preserves the fibre product orientation above,
as one sees by deforming the sphere operators to complex-linear ones.
Only the
prescribed node is smoothed here. We handle additional bubbles,
including those at the node, by a dimension estimate.

\smallskip
\noindent\emph{Adding the bubbled limits.}
The manifold $\cW$ need not be compact. To compactify it, use the
graph almost complex structure of Definition~\ref{def:stable-graph} for
$K^{\rm amb}_w$. It is tamed by $\Omega=C(\nu_L+\nu_R)+\omega$
for a single large constant $C$, where $\nu_L,\nu_R$ are the
normalised area forms on the factors. The area of every graph in the family is
$2C+\omega(\beta)$, independent of $t$.

Let $\bW$ be the compactification of $\cW$ by stable graphs
$(\mathbf g,F):\Sigma\to \PP^1_L\times \PP^1_R\times M$ with
$(t,w)\in[0,1]\times EC_p^N$, the two specified outer markings
and $F_*[\Sigma]=\beta$. The projections $\mathbf g=(g_L,g_R)$
have degree one on each factor and are holomorphic for the graph
almost complex structure. The equations are
\[
 \dbar\mathbf g=0,\qquad
 \dbar_J F=K_w^{\rm amb}(\mathbf g,F)\circ d\mathbf g,\qquad
 \mathbf g(\Sigma)\subset C_t .
\]
For $t>0$ we have $g_R=tg_L$, so both maps parametrise the same
principal component. At $t=0$ the two principal components map
isomorphically to the two axes. On the left component $g_L$ gives
the parametrisation and $g_R=0$, while on the right $g_R$ gives
the parametrisation and $g_L=\infty$.
We divide by isomorphisms of marked maps and by $C_p$.
A component on which both projections are constant is called
\emph{vertical}. On it $F$ satisfies the homogeneous equation.
The graphs without vertical components are exactly $\cW$.

Define the Uhlenbeck compactification $\hW$ as a fibrewise quotient
of $\bW$. For $t>0$ we obtain $\hW_t$
by applying Definition~\ref{def:uhl} in the coordinate $z_L$. For a stable graph
in the fibre $\bW_0$ at $t=0$, let $v_L,v_R$ be the principal maps
and $R\subset C_0$ the set of bubbling points away from the node. Write $B_r$
for the total tree class at $r\in R$ and $B$ for the total tree class
at the node, zero if there is no tree. Identifying graphs with the
same data modulo $C_p$ gives
\[
 \hW_0\coloneqq\left\{
 \bigl[w,v_L,v_R,\{(r,B_r):r\in R\},B,F(q_0),F(q_\infty)\bigr]_{C_p}
 \;\middle|\; [w,\mathbf g,F]\in\bW_0
 \right\}.
\]
If $B=0$, the principal maps $v_L, v_R$ meet directly, since every nonempty
vertical tree has positive area. If $B\ne0$, we forget the tree
itself but retain its class $B$. The principal maps still determine
its two attaching values $x_L=v_L(\infty_L)$ and $x_R=v_R(0_R)$,
which may differ. Such a point lies in $\hW_0\setminus \cW_0$, where
Proposition~\ref{p:gluing} makes no claim about gluing.

\begin{proposition}[Dimension of the added locus]\label{p:W}
For the same generic data, $\hW$ is compact metrisable and contains
$\cW$ as an open subspace. The complement $\cS=\hW\setminus \cW$ and its
end fibres $\cS_i=\hW_i\setminus \cW_i$ satisfy
\[
 \dim \cS\le D(\beta)-1,\qquad
 \dim \cS_i\le D(\beta)-2\quad(i=0,1).
\]
\end{proposition}

\begin{proof}
Gromov compactness applies to the graphs since their area is
$2C+\omega(\beta)$ and the condition $\mathbf g(\Sigma)\subset C_t$
is closed, as is the equivalence relation (again, by Gromov compactness).

For $t>0$ the domain is a smooth sphere. Any variation of the
perturbation supported on a disc in $C_t$ away from the node
neighbourhood extends to the ambient manifold. We can make such
variations equivariant by working near a lift of $[w]$ and translating
by $C_p$. Thus the argument of Proposition~\ref{p:uhl} gives
\[
 \dim\cS_1\le D(\beta)-2,\qquad
 \dim(\cS|_{(0,1]})\le D(\beta)-1,
\]
where the additional dimension comes from varying $t$.

At $t=0$ we can vary the perturbations independently on the two axes
away from the node. Thus for generic data we have transversality both
to the matching diagonal in $(BC_p^N\times M)^2$ and to the tree
incidence conditions. When the axes meet directly, the fibre product
in \eqref{eq:match} has dimension $D(\beta)$. Each bubbling point
away from the node lowers the dimension bound by at least two, as
in Proposition~\ref{p:uhl}.

It remains to consider a tree of class $B\ne0$ joining the two principal components.
Suppose first that there are no other trees. The principal classes
now sum to $\beta-B$, changing the sum of their indices by $-2c_1(B)$.
The existence of the tree joining the two principal components imposes the conditions
\[
 v_L(\infty_L)=x_L,\qquad v_R(0_R)=x_R,
\]
where $(x_L,x_R)$ is a pair of attaching values of the tree.
By Lemma~\ref{l:tree} these pairs vary in dimension at most
$2n+2c_1(B)-2$. The two equalities impose $4n$ conditions in place
of the original $2n$, while the Borel parameter remains common to
both axes. Thus the change in the dimension bound is
\begin{equation}\label{eq:bridge}
  -2c_1(B)+(2n+2c_1(B)-2)-4n+2n=-2 .
\end{equation}
Additional trees away from the node only lower this bound.

Thus $\dim\cS_0\le D(\beta)-2$, and the closed sum theorem on covering dimension
\cite{Eng} gives $\dim\cS\le D(\beta)-1$.
\end{proof}

Thus we can apply the boundary formula \eqref{eq:interval} without
a gluing theorem at any point of $\cS$.

\subsection{The trace lines along the deformation}\label{sec:projection-lines}
For each projection $g_i$, $i=L,R$, take the unique component on
which it has degree one. Identify that component with $\PP^1_i$ by
$g_i$ and use $F$ on it as the principal map. Each tree of total
class $B$ contracted by $g_i$ to $r$ contributes $b(B)[r]$ to
the divisor on $\PP^1_i$.

Use the same initial weight $a$ for both projections, twist by
$\chi^j$ and descend to obtain $\mathcal{L}^L_{a,j}$ and $\mathcal{L}^R_{a,j}$
on $\hW$. The measure in Section~\ref{sec:line} is now
\[
 \eta_i=(g_i)_*F^*\rho,\qquad
 \int_{\PP^1_i} h\,\eta_i=\int_\Sigma(h\circ g_i)F^*\rho .
\]
In particular at $t=0$ the right axis and its trees contribute to
the atom at $\infty_L$ for $g_L$, and the left axis and its trees
to the atom at $0_R$ for $g_R$.
To check continuity across $t=0$, fix one projection $g_i$ and work
before dividing by $C_p$. Under Gromov convergence both
\[
 \eta_i \qquad\text{and}\qquad
 (g_i)_*(\mathbf g,F)^*\Omega
\]
converge in the weak-* topology. Indeed, after reparametrisation the integrals against
$h$ converge on compact subsets of each limiting component away from
the nodes. The omitted parts can be taken to have arbitrarily small
$\Omega$-area since the total area is fixed. This also controls their
contribution to the first integral, since $|F^*\rho|$ is bounded by
a uniform constant times the graph area form.

The second measure detects contracted trees even when their degree
against $b$ vanishes. Its atoms have uniformly positive mass.
For vertical trees this is energy quantisation. For a tree containing
the opposite axis, choose $C$ so that $\frac C2(\nu_L+\nu_R)+\omega$
still tames the graph structure. The tree has degree one under the
other projection, hence $\Omega$-area at least $C/2$. Consequently
a limit of contracted points is again a contracted point. In particular
we exclude the node from both evaluation charts at $t=0$.

Away from these atoms the principal maps converge smoothly on compact
sets in the $g_i$ coordinate. Thus $\eta_i$ converges smoothly there
as well. As in Section~\ref{sec:line}, $L^2$ convergence of the
Poisson potentials and interior elliptic regularity give smooth
convergence of the corrected connections there. The parallel
transport defining the transition maps is therefore continuous
across $t=0$. It is equivariant and depends only on the retained data.

At $t=1$ we obtain exactly the bundles for the concatenated list.
For $0<t<1$ the coordinate change $z_R=tz_L$ need not preserve
the round metric. We do not identify the two connections along
this part of the family. It suffices that each construction gives
a continuous bundle with its stated restrictions at the two ends.
For a pair in $\cW_{\beta_L,\beta_R}$ the two divisors are
\[
                 b(\beta_R)[\infty_L],\qquad b(\beta_L)[0_R].
\]
Thus Proposition~\ref{prop:poles} gives
\begin{equation}\label{eq:shift}
    \mathcal{L}^L_{a,j}\cong\pr_L^*\mathcal{L}_{a,j},\qquad
    \mathcal{L}^R_{a,j}\cong\pr_R^*\mathcal{L}_{a+b(\beta_L),j}.
\end{equation}
The projections on the right refer to the two factors of
\eqref{eq:match}.
In particular the left component has precisely the effect on the
right-hand operation predicted by multiplication of the input
monomial by $Q^{\beta_L}$.

\subsection{Forgetting the intermediate marked value on a bubble tree}\label{sec:joining}
There is one point to settle before using \eqref{eq:shift} in an
integral. The fibre product of the two
compactified moduli spaces records the common marked value in $M$. The space $\hW_0$ may have forgotten
this value.

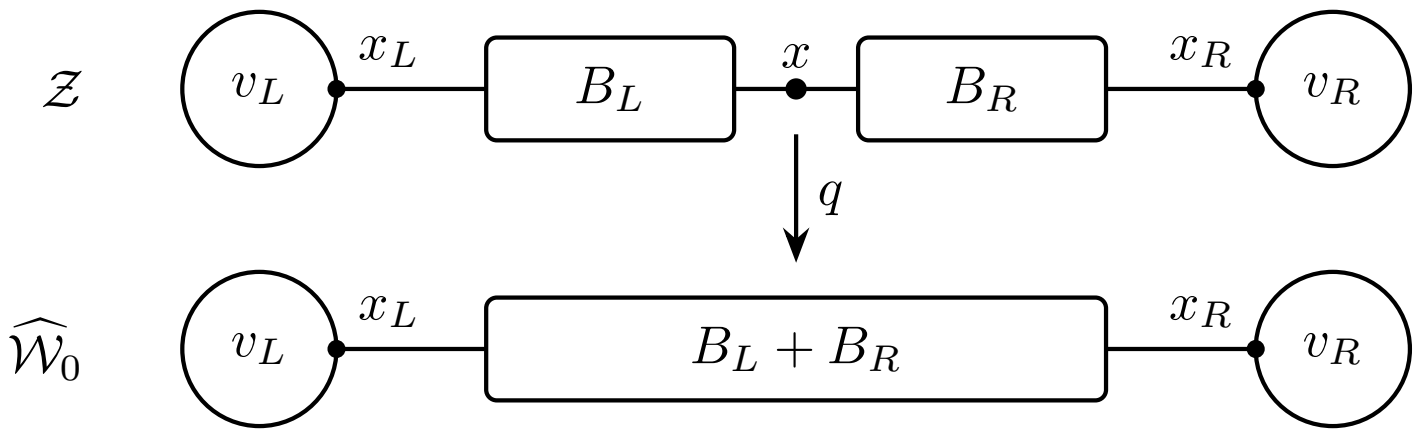
\begin{figure}[ht]
\centering
\begin{tikzpicture}[font=\small,thick,>=Stealth]
\foreach \y in {0,-1.72}{
 \draw (0,\y) circle (.51);
 \draw (7.1,\y) circle (.51);
 \node at (0,\y) {$v_L$};
 \node at (7.1,\y) {$v_R$};
 \fill (.51,\y) circle (1.7pt) node[above right] {$x_L$};
 \fill (6.59,\y) circle (1.7pt) node[above left] {$x_R$};
}
\draw (.51,0)--(1.5,0) (5.6,0)--(6.59,0);
\draw[rounded corners=2pt] (1.5,-.34) rectangle (3.14,.34);
\draw[rounded corners=2pt] (3.96,-.34) rectangle (5.6,.34);
\node at (2.32,0) {$B_L$};
\node at (4.78,0) {$B_R$};
\draw (3.14,0)--(3.96,0);
\fill (3.55,0) circle (2pt) node[above] {$x$};
\node[anchor=east] at (-1.02,0) {$\cZ$};
\node[anchor=east] at (-1.02,-1.72) {$\hW_0$};
\draw[->] (3.55,-.30)--(3.55,-1.15) node[midway,right] {$q$};
\draw (.51,-1.72)--(1.5,-1.72) (5.6,-1.72)--(6.59,-1.72);
\draw[rounded corners=2pt] (1.5,-2.06) rectangle (5.6,-1.38);
\node at (3.55,-1.72) {$B_L+B_R$};
\end{tikzpicture}
\caption{The matching space $\cZ$ specifies the common marked value
$x$. The map $q$ forgets $x$ and adds the two tree classes. The
principal maps still determine $x_L$ and $x_R$ in $\hW_0$.}
\label{fig:join}
\end{figure}

Fix $\beta=\beta_L+\beta_R$ and use the two compactifications
of Definition~\ref{def:uhl},
\[
      \hM_L=\hM_{\beta_L, N}(K^L),\qquad \hM_R=\hM_{\beta_R, N}(K^R),
\]
with their own two marked evaluations. On the left the joining
mark is the output, and on the right it is the input. In particular
the Borel parameter and the evaluation at the joining mark must both
match. Set
\[
  \cZ=\hM_L\times_{BC_p^N\times M}\hM_R,\qquad
  q:\cZ\longrightarrow \hW_0 .
\]
To define $q$, choose a lift $w\in EC_p^N$ of the common Borel
parameter $[w]$. This fixes a unique lift of each point of the
matching pair. Take stable representatives, identify the two
joining marks and pass to $\hW_0$. Changing $w$ acts on both
representatives by the same element of $C_p$, so the result is
independent of this choice. For example,
if there is a tree at each of the two joining marks, the two trees
form one connected tree over the node. Its ends are the values of
the two principal maps. The value at which the trees were joined
can be a third point of $M$. The map $q$ forgets that point. In Figure~\ref{fig:join} the two end values $x_L$
and $x_R$ need not agree. The equality used in forming the fibre
product is the equality of the two copies of $x$.

In the figure, $B_L$ and $B_R$ are the total homology classes of
the trees at the two joining marks before identification. They
are parts of $\beta_L$ and $\beta_R$, respectively. The vertical
tree at the node of the joined map has class $B_L+B_R$.

The bubbling locus in $\cZ$ can have larger dimension than its image
in $\hW_0$ under $q$. For a tree of class $B=B_L+B_R$, the estimate
used in \eqref{eq:bridge} bounds the dimension of the pairs $(x_L,x_R)$ by
$2n+2c_1(B)-2$. In $\cZ$ we also retain $x$. For example, suppose
$\dim M=6$ and the two trees in Figure~\ref{fig:join} are copies of
the same embedded sphere of Chern number zero. The pair $(x_L,x_R)$
varies in four real dimensions. Even with both ends fixed, we can
move the two joining marks together along the sphere, giving two
more real dimensions in $\cZ$ while the point of $\hW_0$ stays fixed.

In particular, sections chosen independently on the two factors
of $\cZ$ may depend on $x$ and hence fail to descend along $q$.
We will instead choose a section on $\hW_0$ and pull it back to
$\cZ$. For this we need continuity of $q$ and an identification
of the bundles on all matching pairs.

First, $q$ is continuous. Take stable representatives with
matching evaluations and identify the two marks to form the node. Gromov convergence on the two sides gives Gromov
convergence of the joined maps, by keeping this node unsmoothed.
The resulting point of $\hW_0$ depends only on the retained data on the two sides.
In particular one adds the two tree classes at the joining point.
The space of pairs of matching stable graphs is compact and maps
onto the Hausdorff space $\cZ$, so this surjection is a quotient
map. This proves continuity of $q$. Over $\cW_0$ its image is exactly
$\cW_{\beta_L,\beta_R}$, and there it is the identity in the
description \eqref{eq:match}.

Write $\hat v_L,\hat v_R$ for the two lifts before joining and
$D_L=D_{\hat v_L}$, $D_R=D_{\hat v_R}$ for their divisors.
On the joined graph, $g_L$ contracts the entire right graph to
$\infty_L$, and $g_R$ contracts the entire left graph to $0_R$.
Thus the divisors on $\PP^1_L$ and $\PP^1_R$ after joining are,
respectively,
\begin{equation}\label{eq:joined-divisors}
    D_L+b(\beta_R)[\infty_L],\qquad D_R+b(\beta_L)[0_R].
\end{equation}
For instance, in Figure~\ref{fig:join} the coefficient of $[\infty_L]$
in $D_L$ is already $b(B_L)$, and $\beta_R$ includes $B_R$.
Thus the tree at the node contributes $b(B_L)+b(B_R)$ exactly
once to the first divisor. Neither divisor depends on the value $x$
at which the trees were joined.

By Proposition~\ref{prop:poles}, \eqref{eq:shift} therefore extends
over the whole matching space as follows.
\[
 q^*\mathcal{L}^L_{a,j}\cong\pr_L^*\mathcal{L}_{a,j},\qquad
 q^*\mathcal{L}^R_{a,j}\cong\pr_R^*\mathcal{L}_{a+b(\beta_L),j}.
\]
Here $\pr_L,\pr_R$ are the projections of $\cZ$ to its two factors.
The identifications are continuous even at bubbles on the joining
marks, since the degrees added in \eqref{eq:joined-divisors} are
fixed for this splitting.

\subsection{Composition by the diagonal}

\begin{proof}[Proof of Theorem~\ref{t:compose}]
Let $f:\hW\to Y$ record the Borel parameter and the two outer
marked values. On $\hW$ take the bundle
\[
 E=\bigoplus_{j\in I}\mathcal{L}^L_{a,j}\oplus
   \bigoplus_{j\in I'}\mathcal{L}^R_{a,j},\qquad r=|I|+|I'|.
\]
Take homogeneous $x,y\in H^*(T;\F_p)$ with
$|x|+|y|=D(\beta)-2r$, where $T=BC_p^N\times M$. Choose a
smooth singular cycle $\varphi:A\to Y=BC_p^N\times M^2$ with
\[
 \operatorname{PD}(\varphi_*[A])=p_0^*x\smile p_\infty^*y .
\]
At $t=1$ the two projections agree.
By Propositions~\ref{p:gluing} and~\ref{p:W} we can apply the boundary
formula \eqref{eq:interval} to obtain
\[
 \int_T T_{I\sqcup I',a,\beta}(x)\smile y
 =\int_{\hW_1}e(E)\smile f^*\operatorname{PD}(\varphi_*[A])
 =\int_{\hW_0}e(E)\smile f^*\operatorname{PD}(\varphi_*[A]) .
\]

Since $\dim A=2n-2c_1(\beta)+2r$, we can compute the last integral
by Lemma~\ref{lem:tests}. Choose $\varphi$
transverse on all faces to the outer evaluations on $\cW_0$ and
on the families in the proof of Proposition~\ref{p:W}. The dimension
bound for the incident bubbling locus is then
\[
 D(\beta)-2+\dim A-\dim Y=2r-2,
\]
including trees at the node by \eqref{eq:bridge}. Forgetting the simplex
variables preserves this bound since the projection is smooth
in the retained coordinates for each fixed type.
Thus we can choose a section $\sigma$ of $E|_{\hW_0}$ by Lemma~\ref{lem:choose-section}.
All solutions of $f(u)=\varphi(z)$, $\sigma(u)=0$ are unbubbled and
transverse. Group the finitely many solutions by the classes of
the two principal maps and write $N_{\beta_L,\beta_R}$ for the
signed count for each splitting.

\smallskip
\noindent\emph{Extending the section.}
Fix $\beta_L+\beta_R=\beta$. On $\hM_L\times\hM_R$ put
\[
 E'=\pr_L^*\mathcal{L}_{a,I}\oplus\pr_R^*\mathcal{L}_{a+b(\beta_L),I'} .
\]
By Section~\ref{sec:joining}, $E'|_{\cZ}\cong q^*(E|_{\hW_0})$.
Thus $q^*\sigma$ is a section of $E'$ on the closed subset
$\cZ\subset\hM_L\times\hM_R$. Extend it to a continuous section
$\widetilde\sigma$ on $\hM_L\times\hM_R$.
Near each solution $\cZ$ is a smooth transverse fibre product
and the bundle identification is smooth in evaluation frames.
We can therefore extend smoothly there first in normal coordinates
and patch with the continuous extension by a cutoff.

To impose matching, use the maps
\[
 \begin{aligned}
 h(l,r)&=\big((\pi(l),\ev_\infty(l)),(\pi(r),\ev_0(r))\big)
          \in T^2,\qquad T=BC_p^N\times M,\\
 f'(l,r)&=(\pi(l),\ev_0(l),\ev_\infty(r))\in Y .
 \end{aligned}
\]
Since $h^{-1}(\Delta_T)=\cZ$ and $f'|_{\cZ}=f\circ q$, the equations
\[
 f'(l,r)=\varphi(z),\qquad \widetilde\sigma(l,r)=0,\qquad
 h(l,r)\in\Delta_T
\]
have exactly the solutions counted by $N_{\beta_L,\beta_R}$.
Indeed a bubble on either side retains positive area after joining,
and on the unbubbled locus $q$ is the identification \eqref{eq:match}.
In particular we need no dimension bound on the bubbled pairs in $\cZ$.

On the open product $h$ is transverse to $\Delta_T$ by the proof of
Proposition~\ref{p:W}. Restricting the first two equations to its
inverse image recovers the transverse equations on $\cW_{\beta_L,\beta_R}$.
The signs agree since \eqref{eq:match} puts the normal directions
last and $\dim A$ is even. The open product has dimension
$D(\beta)+\dim T$ and its complement has codimension at least two
by Proposition~\ref{p:uhl} and the product and closed sum theorems
for covering dimension \cite{Eng}. Hence Remark~\ref{rk:extra-incidence}
gives
\begin{equation}\label{eq:one-match}
 N_{\beta_L,\beta_R}
 =\int_{\hM_L\times\hM_R}(e(\mathcal{L}_{a,I})\boxtimes e(\mathcal{L}_{a+b(\beta_L),I'}))
 \smile(f')^*\operatorname{PD}(\varphi_*[A])\smile h^*[\Delta_T]^\vee .
\end{equation}

\smallskip
\noindent\emph{Composition.}
Write $T_L=T_{I,a,\beta_L}$ and $T_R=T_{I',a+b(\beta_L),\beta_R}$.
In \eqref{eq:one-match} we may evaluate $x$ at the input on the
left and $y$ at the output on the right, each with its own Borel
parameter. Indeed, after multiplication by $h^*[\Delta_T]^\vee$
the two pullbacks of any Borel class agree, since the two projections
$T^2\to T$ agree on the diagonal.

Choose a homogeneous basis $e_j$ of $H^*(T;\F_p)$ and its dual
$e^j$ with $\int_T e_i\smile e^j=\delta_i^j$. With the normal
orientation of Section~\ref{app:compsign} we have
\[
 [\Delta_T]^\vee=\sum_j(-1)^{|e^j|}e^j\boxtimes e_j .
\]
Indeed, pair both sides on the left with $e_i\boxtimes e^k$.
The sign comes from moving $e^k$ past $e^j$, since $\dim T$ is odd
and $e_j,e^j$ have opposite parity. In \eqref{eq:one-match} the
same sign occurs when we move $y$ past $e^j$, as only terms with
$|y|\equiv |e^j|\bmod 2$ contribute on the right factor.
Applying \eqref{eq:pushforward} on each sphere therefore gives
\begin{equation}\label{eq:alpha-expansion}
 \begin{aligned}
 N_{\beta_L,\beta_R}
 &=\sum_j\left(\int_T T_L(x)\smile e^j\right)
          \left(\int_T T_R(e_j)\smile y\right)\\
 &=\int_T T_R(T_L(x))\smile y .
 \end{aligned}
\end{equation}
Here the integral of an exterior product factors by \eqref{eq:int},
since the exterior product of the two compactly supported lifts
is the lift on $\hM_L\times\hM_R$.
The last equality expands $T_L(x)$ in the basis
$e_j$. Summing over the splittings and using Poincar\'e duality on
$T$ proves \eqref{eq:comp}.

Finally, on input $Q^\gamma x$ the first operation has weight
$a=b(\gamma)$. Its term in class $\beta_L$ has Novikov factor
$Q^{\gamma+\beta_L}$, so \eqref{eq:T} assigns the second operation
weight $b(\gamma+\beta_L)=a+b(\beta_L)$. This is precisely the shift
above, and hence $T_{I\sqcup I'}=T_{I'}T_I$.
\end{proof}

\begin{remark}\label{rk:why-euler-classes}
The advantage of using Euler classes in \eqref{eq:one-match} is that
we can choose the section on $\hW_0$, where we have the requisite
dimension bound on the bubbling locus. To see the composition directly
by intersecting pseudocycles, one would like to use a section of the
form $(l,r)\mapsto(\sigma_L(l),\sigma_R(r))$. The two components of
$\widetilde\sigma$ may each depend on both maps. In a homotopy to
such a split section, the restriction to $\cZ$ may depend on the
intermediate marked value forgotten by $q$ (Figure~\ref{fig:join}).
Thus the dimension bound on $\hW_0$ alone does not exclude bubbled
solutions during the homotopy. Multiplicativity of the Euler class
gives the factorisation in \eqref{eq:one-match} without this
additional cobordism argument.
\end{remark}

\subsection{The product over the characters and logarithmic \texorpdfstring{$p$}{p}-curvature}
\begin{proof}[Proof of Theorem~\ref{t:main}]
Proposition~\ref{p:steenrod} identifies $Q\Sigma_b$ with $T_{I_p}$.
Applying Theorem~\ref{t:compose} to the list $I_p$, then using
Proposition~\ref{p:one} for each factor, gives
\begin{equation}\label{eq:computed}
       T_{I_p}=(D_b+(p-1)u)\cdots(D_b+u)D_b
               =D_b^p-u^{p-1}D_b .
\end{equation}
The last equality is the homogenisation of
$\prod_{j\in\F_p}(t+j)=t^p-t$. It applies since $D_b$ commutes
with multiplication by $u$, even though $\partial_b$ and $b*$
need not commute with one another.

On ordinary inputs only powers of $u$
occur, so every odd equivariant component vanishes. The composition
formula kept every intermediate spherical class, so the result holds coefficientwise.
\end{proof}

\begin{samepage}
\begin{example}
For $M=\PP^1$, let $b$ be the positive generator,
$q=Q^{[\PP^1]}$ and $p=3$. In the ordered basis $(1,b)$,
$b*b=q$ gives
\[
  D_b(1)=b,\qquad D_b(b)=q,\qquad D_b(q)=uq+qb.
\]
Applying $D_b$ once more to $uq+qb$ gives
$u^2q+2uqb+q^2$. Hence Theorem~\ref{t:main} yields
\[
          Q\Sigma_b=
           \begin{pmatrix} uq & q^2\\ q-u^2&-uq\end{pmatrix}.
\]
The terms linear in $u$ distinguish the two possible signs for
the degree two parameter. They come from differentiating $q$
after an earlier insertion has contributed the sphere class.
\end{example}
\end{samepage}

\appendix
\addtocontents{toc}{\protect\newpage}
\section{Cycles in \texorpdfstring{$BC_p^N$}{BCpN} and the sign of the degree two class}\label{sec:integration}\label{app:cells}
We give explicit homology classes for the coefficient calculation
in Section~\ref{sec:orbitcount}. Write $\Delta_i$ for the following
cells in $EC_p^N$, distinguishing them from the standard simplices
$\Delta^i$ used to represent singular chains.
In $EC_p^N$ write $w=(w_0,\ldots,w_N)$. For $0\le l\le N$ use
the closed cells
\[
\begin{split}
 \Delta_{2l}&=\{w_j=0\ (j>l),\ w_l\in[0,\infty)\},\\
 \Delta_{2l+1}&=\{w_j=0\ (j>l),\
          w_l\in \{r e^{i\alpha}:r\ge0,\ 0\le\alpha\le 2\pi/p\}\}.
\end{split}
\]
Orient them at $w_l=1$ by the complex coordinates before $w_l$,
followed in the odd case by increasing argument. In cellular chains
\begin{equation}\label{eq:cellbd}
 \partial\Delta_{2l}=\sum_{j=0}^{p-1}g^j\Delta_{2l-1},\qquad
 \partial\Delta_{2l+1}=g\Delta_{2l}-\Delta_{2l},
\end{equation}
with negative subscripts zero. These follow by the boundary
orientation of the hemisphere and the sector, respectively. At $p=2$
the sector is a half-plane with the indicated subdivision of its
boundary. The projected cells are cycles over $\F_p$ giving one basis
element in every dimension through $2N+1$. In accordance with
\cite[\S2a]{SW} choose $\langle\theta,\Delta_1\rangle=1$. Then
\begin{equation}\label{eq:cell}
  \langle u^l,\Delta_{2l}\rangle
  =\langle u^l\theta,\Delta_{2l+1}\rangle=(-1)^l .
\end{equation}
For example, the even cell projects with positive degree one
onto the open top cell of $\mathbb{CP}^l$, and $u$ is minus the
hyperplane class. In the odd cell the extra arc traverses the
quotient circle once in the positive direction. To obtain smooth
singular cycles, triangulate the hemispheres and sectors with
compatible triangulations on their common faces and translates,
and project the oriented simplices. Such triangulations can be made
by writing the sphere as the join of its coordinate circles, dividing
each circle into congruent arcs with endpoints including the $p$-th
roots of unity. Take the joins of those subdivisions, then radially
project the resulting polyhedral sphere to the unit sphere.
Use at least three arcs on each circle, with their number a multiple
of $p$. A barycentric subdivision orders the vertices consistently
on common faces and under the group action. The projected boundary
cancels modulo $p$ by \eqref{eq:cellbd}. This construction is also
compatible with the inclusions in the next dimension.
%
\section{Gluing the two principal spheres}\label{sec:glue}

We prove the local assertion of Proposition~\ref{p:gluing}.
Fix $[w,v_L,v_R]\in \cW_0$. The domain at this point consists of
the two axes meeting at a single node. The domain deformation is
$xy=t$ with $x=1/z_L$, $y=z_R$. We work with the space $\cW$
throughout this appendix.
The chart will be smooth relative to the interval in the sense
explained below.

\subsection{Surjectivity of the linearised equations with a common Borel parameter}\label{app:linear}
Choose a lift $w$ of $[w]$. Let $D_L,D_R$ denote the derivatives in the
map variables of $\dbar_J v_i-K_w^i(\cdot,v_i)$ on the two axes,
and $P_L',P_R'$ their derivatives in $w$. Write
$x=v_L(\infty)=v_R(0)$. The regularity condition on this pair is that
\[
(\dot w,\xi_L,\xi_R)\longmapsto
\big(D_L\xi_L+P_L'\dot w,\
     D_R\xi_R+P_R'\dot w,\
     \xi_R(0)-\xi_L(\infty)\big)
\]
is onto. Here $\xi_i$ are sections of $v_i^*TM$ of class
$W^{1,q}$, $q>2$, and the first two targets consist of $L^q$
antilinear one-forms. Equivalently the first two rows restricted
to pairs of sections with equal node value are onto, since the
difference map on all pairs surjects onto $T_xM$. Denote this
restricted map by $D\xi+P'\dot w$.
The individual operators with $w$ fixed need not be onto.

\subsection{Applying Swaminathan's gluing theorem with varying Borel parameter}\label{app:swami}
We use \cite[\S3.1, Theorems 3.5 and 4.14, Lemma 4.15 and
\S4.4]{Swa}. The domains are the fibres of a proper flat analytic
family of prestable curves over a complex base. Here use
$Y_RX_L=tY_LX_R$ over a complex disc, with its two marked sections.
We restrict to real $t\ge0$ at the end. The theorem concerns maps
on these given domains. The allowed perturbation is a linear
function of an auxiliary finite-dimensional real vector, smooth
in the domain and target variables, supported away from the nodes
and properly over the base. At a regular solution it gives a
local product over the base, with fibre coordinates modelled on
the kernel. Relative smoothness means that derivatives in fibre
variables are continuous also as the base varies. This applies
in particular to evaluation along a marked section and to the
auxiliary parameter.

Our perturbation can depend nonlinearly on $w$. To retain this
variable in the regularity condition, use the target
$M\times\C^{N+1}$ with structure $J\oplus i$. Let $\lambda_0$ be a
smooth function of the radius equal to one near $1$ and zero near
$0$ and outside a compact interval. Extend the restricted ambient
term to this target by
\[
 \widetilde K(z,x,h)=
        \lambda_0(|h|)K_{h/|h|}(z,x)
\]
for $h\ne0$, and by zero near the origin. The notation $K$ includes
restriction to the vertical tangent of the family on its smooth
locus. For $(v,h):C_t\to M\times\C^{N+1}$ and $e\in\R$ take
\begin{equation}\label{eq:extended}
               \dbar_Jv=e\widetilde K(\cdot,v,h),\qquad
               \dbar h=0 .
\end{equation}
The perturbation is linear in $e$ and has proper support by the
radial cutoff, compactness of $M$ and vanishing near the node.
Every holomorphic $h$ is constant on each sphere, hence constant
on the connected domain. The original problem is exactly the
locus $e=1$, $|h|^2=1$. Scalar multiplication by $\zeta$ on $h$
preserves this construction together with the given domain action.

To check regularity at $h=w$, $e=1$, the derivative of
\eqref{eq:extended} has the form
\[
 (\xi,\eta,\dot e)\longmapsto
 \big(D\xi-(\partial_h\widetilde K)\eta-\dot e K_w,\
       \dbar\eta\big).
\]
All sections match at the node. The last row is onto with kernel
the constants, since the domains have arithmetic genus zero. Indeed one solves on each sphere and adjusts a
constant to match. After solving this row, we may add any
constant $c\in T_w EC_p^N$ to $\eta$. Its contribution to the first
row is $P'c$. The original regularity therefore solves the
remaining equation already at $\dot e=0$.

We must also check that the two restrictions are transverse
\emph{on the enlarged solution space}. Given prescribed variations
$a,b$ of $e,|h|^2$, take $\dot e=a$ and $\eta=bw/2+c$, with
$c\in T_w EC_p^N$. This is constant and the radial derivative of
$\widetilde K$ vanishes near the unit sphere. The remaining
tangent equation is $D\xi+P'c=aK_w$, which is solvable.
Thus $(e,|h|^2)$ is a relative submersion. Evaluation of $h$ at
the input gives its constant value as a relatively smooth
function. By \cite[Lemmas 5.7 and 5.10]{Swa} the indicated level
set is a relative manifold, also after restriction to the real
half-interval. This proves the chart assertion. Passing to the
finite quotient is local on a neighbourhood of a lift. There
is no domain automorphism quotient, since the graph projections
fix the coordinates.

The topology defined by convergence of graphs in \cite[\S3.2]{Swa} agrees here with the
stable topology. Convergence to a point of $\cW_0$ gives smooth
convergence on compact subsets of both punctured components and
vanishing oscillation on the remaining neck. Conversely a
sequence converging in graph topology to this map has no
nonconstant vertical component in any stable limit, since its
limiting graph has a single value over each point of $C_0$.
Stability excludes purely constant extra trees. Gromov compactness
then gives the claimed convergence.

\end{document}